\documentclass[11pt]{article}
\usepackage[a4paper,margin=28mm]{geometry}
\usepackage[T1]{fontenc}
\usepackage{lmodern}
\usepackage{amsmath,amssymb,amsthm,mathtools}
\usepackage{microtype}
\usepackage{xcolor}
\usepackage[colorlinks=true,linkcolor=blue!60!black,citecolor=blue!60!black,urlcolor=blue!60!black]{hyperref}
\hypersetup{pdftitle={Weighted Euler products and real-rootedness},
 pdfkeywords={weighted Euler transform, symmetric decomposition, Ehrhart polynomial, real-rootedness}}
\numberwithin{equation}{section}
\newtheorem{theorem}{Theorem}[section]
\newtheorem{proposition}[theorem]{Proposition}
\newtheorem{lemma}[theorem]{Lemma}
\newtheorem{corollary}[theorem]{Corollary}
\theoremstyle{definition}

\theoremstyle{remark}
\newtheorem{remark}[theorem]{Remark}
\newcommand{\R}{\mathbb R}
\newcommand{\E}{\mathcal E}
\newcommand{\A}{\mathcal A}
\newcommand{\B}{\mathcal B}
\renewcommand{\Re}{\operatorname{Re}}
\renewcommand{\Im}{\operatorname{Im}}
\newcommand{\lc}{\operatorname{lc}}
\newcommand{\sech}{\operatorname{sech}}
\newcommand{\csch}{\operatorname{csch}}
\newcommand{\fall}[2]{#1^{\underline{#2}}}
\newcommand{\Def}{\overset{\text{def}}{=}}
\newcommand{\G}{\Gamma}
\title{Weighted Euler products and real-rootedness}
\author{Ethan Torres\\
\emph{University of Illinois, Urbana-Champaign}\\
ethanjt2@illinois.edu}
\begin{document}
\maketitle

\begin{abstract}
For a positive real parameter $c$, we study the weighted Euler product induced by multiplication of polynomial inputs whose generating functions are weighted by $(c)_k/k!$, where $k=0,1,2,\ldots$ and $(c)_k$ denotes the rising factorial. We prove that this product preserves nonnegative and $\gamma$-positive symmetric decompositions precisely when $0<c\leq 1$. Using differential representations of the weighted Euler transform in terms of hyperbolic kernels, we establish sufficient conditions for real-rootedness and prove that, in the unweighted case $c=1$, repeated multiplication by a linear factor eventually restores real-rootedness under suitable positivity conditions. In particular, we show that the $h^*$-polynomial of any lattice polytope has only simple negative zeros after taking its Cartesian product with sufficiently many copies of any fixed positive-length lattice segment.
\end{abstract}


\section*{Statement of AI Usage}

Artificial intelligence tools were utilized solely as a research and writing assistant, not as a replacement for the author’s original work. Specifically, AI was used to: (1) validate numerical estimates for large \(N\); (2) assist in reconstructing the Reeve Tetrahedron recovery from known literature; (3) survey existing literature to contextualize the novel results of this paper; and (4) perform standard grammar checking and language refinement. AI was not used in the formulation or development of the mathematical proofs in Sections 1–7, serving only in an assistive capacity in Section 8. The author explicitly notes that this is not an AI-generated proof and takes full responsibility for the integrity and accuracy of all content herein.

\section{Introduction}
\label{sec:intro}

An important problem in the study of P\'olya frequency sequences and real-rooted polynomials is to determine which properties are preserved under multiplication of polynomially interpolated sequences. Wagner \cite{Wagner} proved that the Hadamard product of two such P\'olya frequency sequences is again a P\'olya frequency sequence. More recently, Br\"and\'en, Ferroni and Jochemko \cite{BFJ} studied the preservation of ultra log-concavity, $\gamma$-positivity and symmetric decompositions under Hadamard products. It is therefore natural to investigate how this and other properties of generating-function numerators extend to weighted polynomial sequences and, more generally, under what conditions multiplication can induce properties not initially possessed by the individual sequences. These are the principal questions of this paper.

In our study of the real-rootedness of zigzag Eulerian polynomials \cite{TorresZigzag}, we developed an approach in which the numerator of a generating function is studied through differential operators acting on an associated meromorphic kernel. In particular, the distribution of the poles of the kernel and the behavior of its successive derivatives provide information about the location of the zeros of the numerator. The applicability of this construction is not restricted to the zigzag Eulerian polynomials, and its extension to more general polynomial sequences motivates this study of weighted Euler products.

For a real number $c>0$ and a nonzero polynomial $F\in\R[k]$ of degree $d$, we define its weighted Euler numerator $H_{c,F}\in\R[t]$ by
\begin{equation}
H_{c,F}(t)\Def(1-t)^{c+d}
\sum_{k\geq0}\frac{(c)_k}{k!}F(k)t^k,
\end{equation}
where $(c)_0=1$ and $(c)_k=c(c+1)\cdots(c+k-1)$ for integers $k\geq1$. The case $c=1$ corresponds to the ordinary generating function of the polynomial sequence $(F(k))_{k\geq0}$. Multiplication of polynomial inputs $F$ and $G$ induces a product on their weighted Euler numerators by associating $H_{c,F}$ and $H_{c,G}$ with $H_{c,FG}$. We refer to this as the weighted Euler product.

Additionally, we observe in recent literature that the weighted numerator $H_{c,F}$ appears in the work of Karp and Vishnyakova \cite{KV} under the name of generalized $f$-Eulerian polynomials. They establish sufficient conditions on the zeros of the polynomial input that determine the reality and location of the zeros of its weighted numerator. Furthermore, building on Wagner's work in \cite{Wagner}, Cheng and Xin \cite{CX} subsequently established weighted extensions of real-rootedness and $\gamma$-positivity preservation for arbitrary $c>0$. We refer to their paper for those preservation results. In Sections 2 and 3 we study the weighted Euler product in homogeneous coordinates and derive explicit expressions for its symmetric components. We prove that the preservation of nonnegative symmetric decompositions and of $\gamma$-positive symmetric decompositions holds in all degrees if and only if $0<c\leq1$. In particular, our results extend those of Br\"and\'en, Ferroni and Jochemko concerning symmetric decompositions and establish the precise range of weights for which these properties are preserved.

In Sections 4 and 5 we develop a differential representation of the weighted Euler transform by considering the family of hyperbolic kernels
\begin{equation}
K_c(z)\Def \frac{1}{(2\cosh(z/2))^c},
\quad c>0.
\end{equation}
The logarithmic substitution $t=-e^{-z}$ allows us to express the weighted Euler numerator in terms of the action of the constant-coefficient differential operator $F(D-c/2)$ on $K_c$, where $D\Def-d/dz$. The resulting representation gives rise to a family of derivative polynomials from which we derive sufficient conditions for real-rootedness. In particular, for $c\geq1$ and $0\leq a\leq c-1$, we prove that $H_{c,F}$ has only real and nonpositive zeros whenever $F$ has nonnegative coefficients in the basis $\{(k+a)^j (k+a+1)^{d-j}\}_{j=0}^{d}.$ This generalizes the corresponding result of Br\"and\'en \cite[Theorem 4.2]{Branden} for $c=1$ and $a=0$. In Section 6 we apply this result to establish that, for $c\geq1$ and $\gamma\in(0,c)$, the weighted Euler numerator of $(k+\gamma)^N W(k)$ has only strictly negative real zeros for all sufficiently large integers $N$, where $W\in\R[k]$ is any polynomial satisfying $W(x)>0$ for all $x\in\R$.

In Section 7 we return to the ordinary Euler transform and establish a stronger restoration result by studying the singularities of the associated kernel. We prove that, for any fixed $0<\gamma\leq1$, if $H_{1,R}$ has nonnegative coefficients and positive constant term, then the numerator of the generating function $\sum_{k\geq0}(k+\gamma)^N R(k)t^k$ has only simple negative zeros for all sufficiently large integers $N$. The proof combines estimates on conjugate-pole contributions with alternating real-axis signs in both tails and an exact degree count. As an application, in Section 8 we prove that for every lattice polytope $P$ and every positive integer $\ell$, the $h^*$-polynomial of the Cartesian product $P\times[0,\ell]^N$ has only simple negative zeros for all sufficiently large integers $N$.

\section{Notation and setup}
\label{sec:transforms}

We denote by $\mathbb N$ the set of nonnegative integers and by
$\R[k]$ the ring of polynomials in $k$ with real coefficients.
Throughout the paper, $c$ denotes a positive real number.
For $x\in\R$ and $j\in\mathbb N$, we write
\[
 (x)_j\Def\prod_{i=0}^{j-1}(x+i),\qquad
 \fall{x}{j}\Def\prod_{i=0}^{j-1}(x-i), \qquad
 \binom{x}{j}\Def\frac{\fall{x}{j}}{j!},
\]
where an empty product is understood to be one.
We denote the leading coefficient of a nonzero polynomial $F$
by $\lc(F)$. All zeros are counted with multiplicity unless
otherwise stated, and nonzero constant polynomials are considered
real-rooted.

A sequence $(a_k)_{k\geq0}$ of real numbers is a P\'olya
frequency sequence (PF sequence) if all minors of the matrix
$(a_{i-j})_{i,j\geq0}$ are nonnegative, where $a_k=0$ for
$k<0$. A finite sequence is PF if its extension by zeros is
PF. By the Schoenberg--Edrei characterization, a finite
nonnegative sequence is PF if and only if its generating
polynomial has only real and nonpositive zeros; see
\cite[Theorem 2.1]{Branden}. We will be concerned primarily
with the PF property of the coefficient sequences of weighted
Euler numerators, rather than that of the infinite weighted
sequences themselves. Let $\E_c:\R[k]\longrightarrow\R[x]$ be the invertible linear operator defined by
\begin{equation}
 \E_c\left(\fall{k}{j}\right)\Def(c)_j x^j,
 \qquad j\in\mathbb N.
 \label{eq:E-transform}
\end{equation}
Since $(c)_j>0$ for every $j\in\mathbb N$, this operator is degree-preserving. In particular, $\E_1$ is the ordinary $\E$-transformation studied in \cite{Branden,Wagner}, since $\E_1\left(\binom{k}{j}\right)=x^j.$ For a nonzero polynomial $F\in\R[k]$ of degree $d$, let $H_{c,F}$ be its weighted Euler numerator as defined in the introduction. Differentiating the binomial series $(1-t)^{-c}=\sum_{k\geq0}\frac{(c)_k}{k!}t^k$ gives
\begin{equation}
 \sum_{k\geq0}\frac{(c)_k}{k!}\fall{k}{j}t^k
 =\frac{(c)_j t^j}{(1-t)^{c+j}}.
\end{equation}
Consequently, if $F(k)=\sum_{j=0}^d f_j\fall{k}{j},$ then
\begin{equation}
 H_{c,F}(t)
 =\sum_{j=0}^d f_j(c)_j t^j(1-t)^{d-j}.
\end{equation}
In particular, $\deg H_{c,F}\leq d$, $H_{c,F}(0)=F(0)$, and $H_{c,F}(1)=(c)_d\lc(F)$. The two transforms are therefore related by
\begin{equation}
\begin{aligned}
 H_{c,F}(t)
 = \sum_{j=0}^d f_j(c)_j t^j(1-t)^{d-j}
 = (1-t)^d\sum_{j=0}^d f_j(c)_j
 \left(\frac{t}{1-t}\right)^j
 = (1-t)^d(\E_c F)\left(\frac{t}{1-t}\right)
\end{aligned}
\label{eq:EH}
\end{equation}
It follows that $H_{c,F}$ has only real and nonpositive zeros if and only if all zeros of $\E_c F$ belong to $[-1,0]$. For convenience, we introduce the interval representation $\A_c F(\sigma)\Def(\E_c F)(-\sigma)$, which defines a degree-preserving linear operator $\A_c:\R[k]\to\R[\sigma]$. Here and below, $\A_cF(\sigma)$ always means $(\A_cF)(\sigma)$, and we write $\A_c[\,\cdot\,]$ when the input is given by an explicit formula, as in $\A_c[(k+\alpha)F]$. Thus
\begin{align}
 H_{c,F}(t)
 &=(1-t)^d(\A_c F)\left(\frac{t}{t-1}\right),
 \label{eq:AH}\\
 \A_c F(\sigma)
 &=(1-\sigma)^d
 H_{c,F}\left(-\frac{\sigma}{1-\sigma}\right).
 \label{eq:inverse-AH}
\end{align}
The weighted numerator $H_{c,F}$ has only real and nonpositive
zeros if and only if all zeros of $\A_c F$ belong to $[0,1]$.
A zero of $\A_c F$ at $\sigma=1$ corresponds to a reduction
in the degree of $H_{c,F}$, whereas a zero at $\sigma=0$
corresponds to a zero of $H_{c,F}$ at the origin. More precisely,
\[
 \deg H_{c,F}
 =d-\operatorname{mult}_1(\A_c F),
\]
where $\operatorname{mult}_1(f)$ denotes the multiplicity of
$1$ as a zero of $f$. We will frequently use the identities
\begin{equation}
 \A_c F(0)=F(0),\qquad
 \A_c F(1)=F(-c),\qquad
 \lc(\A_c F)=(-1)^d(c)_d\lc(F),
 \label{eq:endpoints}
\end{equation}
which follow immediately from \eqref{eq:E-transform} and $\fall{(-c)}{j}=(-1)^j(c)_j$. We will also consider the homogeneous polynomial $h_{c,F}(u,v)\Def v^d H_{c,F}(u/v)$ The degree of the homogenization is always taken to be the degree of the input polynomial $F$, which need not equal
$\deg H_{c,F}$. By \eqref{eq:EH},
\begin{equation}
 (\E_c F)(x)=h_{c,F}(x,x+1).
 \label{eq:homcoord}
\end{equation}

Multiplication in $\R[k]$ induces a bilinear product on the images of $\E_c$. This product is a specialization of the family of bilinear forms studied by Br\"and\'en \cite[Theorem 3.11]{Branden}, and reduces to Wagner's diamond
product \cite{Wagner} when $c=1$. Cheng and Xin \cite[Proposition 2.4]{CX} established the following multiplication formula for arbitrary $c>0$, which we will use to study symmetric decompositions.

\begin{proposition}[Cheng and Xin \cite{CX}]
\label{prop:product}
Let $F,G\in\R[k]$, and put $\varphi=\E_c F$ and $\psi=\E_c G$.
Then
\begin{equation}
 \E_c(FG)(x)
 =\sum_{j\geq0}
 \frac{[x(x+1)]^j}{j!(c)_j}
 \varphi^{(j)}(x)\psi^{(j)}(x).
 \label{eq:diamond}
\end{equation}
Equivalently, writing $\Delta\Def\partial_u+\partial_v$,
we have
\begin{equation}
 h_{c,FG}=\B_c(h_{c,F},h_{c,G}),
 \label{eq:homogeneous-product}
\end{equation}
where
\begin{equation}
 \B_c(h,g)
 \Def\sum_{j\geq0}
 \frac{(uv)^j}{j!(c)_j}
 \Delta^j h\,\Delta^j g.
 \label{eq:B}
\end{equation}
\end{proposition}

\begin{proof}
The first identity can be verified on the binomial basis
$\{\binom kj\}_{j\geq0}$ by introducing the formal parameters $p$ and $q$.
Indeed, by \eqref{eq:E-transform},
\[
 \E_c\bigl((1+p)^k\bigr)
 =\sum_{i\geq0}\frac{(c)_i}{i!}(px)^i
 =(1-px)^{-c},
\]
where $\E_c$ acts coefficientwise in $p$. Since $(1+p)^k(1+q)^k=(1+p+q+pq)^k,$
we obtain
\[
 \E_c\bigl((1+p)^k(1+q)^k\bigr)
 =[1-(p+q+pq)x]^{-c}.
\]
On the other hand,
\[
 \frac{d^j}{dx^j}(1-px)^{-c}
 =(c)_j p^j(1-px)^{-c-j}.
\]
Substitution into the right-hand side of
\eqref{eq:diamond} gives
\begin{align*}
 &\frac{1}{[(1-px)(1-qx)]^c}
 \sum_{j\geq0}\frac{(c)_j}{j!}
 \left(
 \frac{pqx(x+1)}{(1-px)(1-qx)}
 \right)^j\\
 &\qquad=
 \bigl[(1-px)(1-qx)-pqx(x+1)\bigr]^{-c}\\
 &\qquad=[1-(p+q+pq)x]^{-c}.
\end{align*}
Comparing coefficients of $p^i q^j$ proves \eqref{eq:diamond} on the binomial basis and hence, by bilinearity, for arbitrary polynomials $F$ and $G$. For the homogeneous identity, observe that $\frac{d^j}{dx^j}h(x,x+1)=(\Delta^j h)(x,x+1).$ Equations \eqref{eq:homcoord} and \eqref{eq:diamond} therefore give \eqref{eq:homogeneous-product} on the line $(u,v)=(x,x+1)$. Since both sides are homogeneous of degree $\deg F+\deg G$, the identity holds identically. Moreover, it follows directly from \eqref{eq:B} that $\B_c$ preserves coefficientwise nonnegativity and commutes with simultaneous interchange of $u$ and $v$ in its arguments.
\end{proof}
We next recall the symmetric decomposition of a polynomial.
For a homogeneous polynomial $h(u,v)$ of degree $d$, let
$h^\vee(u,v)\Def h(v,u)$. We call $h$ symmetric if $h=h^\vee$.
Every homogeneous polynomial $h$ has a unique decomposition
\begin{equation}
 h=a+ub,
 \qquad
 a=\frac{uh^\vee-vh}{u-v},
 \qquad
 b=\frac{h-h^\vee}{u-v},
 \label{eq:decomp}
\end{equation}
where $a$ and $b$ are symmetric homogeneous polynomials of degrees $d$ and $d-1$, respectively. For $d=0$, we take $b=0$. The decomposition is said to be nonnegative if both $a$ and $b$ have nonnegative coefficients. A symmetric homogeneous polynomial $h$ of degree $d$ is said to be $\gamma$-positive if it has an expansion
\[
 h(u,v)=
 \sum_{i=0}^{\lfloor d/2\rfloor}
 \lambda_i(uv)^i(u+v)^{d-2i},
 \qquad \lambda_i\geq0.
\]
We denote the cone of such polynomials by $\G_d$ and set $\G_{-1}\Def\{0\}$. The symmetric decomposition $h=a+ub$ is said to be $\gamma$-positive if
$a\in\G_d$ and $b\in\G_{d-1}$. The latter property is also referred to as
bi-$\gamma$-positivity \cite{Athanasiadis2018, MaMaYeh2019}. In the analytic part of the paper we use the change of
coordinates
\begin{equation}
 t=-e^{-z},\qquad
 \sigma\Def\frac{1}{1+e^z},\qquad
 D=-\frac{d}{dz},
 \label{eq:log-coordinate}
\end{equation}
where $z\in\mathbb C$, and $D$ is the operator already introduced in Section~\ref{sec:intro}. When $z$ is real we write $z=s$; thus $s$ always denotes the real logarithmic coordinate. For real $s$, these substitutions identify $t\in(-\infty,0)$ and $\sigma\in(0,1)$ with the real line. We use the same letter $\sigma$ for the indeterminate of $\A_cF$ and for the function $\sigma(z)$; this is consistent with \eqref{eq:AH}, since $t/(t-1)=\sigma(z)$ when $t=-e^{-z}$. Finally, in the study of repeated multiplication by a linear factor, $R\in\R[k]$ will denote a fixed polynomial of degree
$d$, $\gamma$ a fixed real parameter, and $N\in\mathbb N$ the number of factors added. We write
\begin{equation}
 H_N(t)\Def H_{c,(k+\gamma)^N R}(t),
 \qquad n\Def N+d.
 \label{eq:restoration-notation}
\end{equation}
In particular,
\[
 \sum_{k\geq0}\frac{(c)_k}{k!}
 (k+\gamma)^N R(k)t^k
 =\frac{H_N(t)}{(1-t)^{c+n}}.
\]
The parameters $c$, $\gamma$ and the polynomial $R$ are held fixed as $N$ varies. Shifts of linear factors appear in three roles, and we keep a separate letter for each: $\alpha$ is a general shift in Section~\ref{sec:kernel}, $a$ is the shift indexing the coefficient cone in Sections~\ref{sec:cone} and~\ref{sec:absorption}, and $\gamma$ is the shift of the repeated factor $(k+\gamma)^N$. Throughout the paper we will use the continuity of polynomial zeros with respect to their coefficients. In particular, the class of nonzero real-rooted polynomials is closed under coefficientwise limits of bounded-degree polynomials, provided that the limit is nonzero.

\section{Symmetric decompositions and the sharp weight range}
\label{sec:symmetric}

The homogeneous representation of the weighted Euler product allows us to study its action on the symmetric components of the numerator polynomials. For $c=1$, Br\"and\'en, Ferroni and Jochemko \cite{BFJ} established the preservation of nonnegative and $\gamma$-positive symmetric decompositions.
It is natural to ask whether these properties are preserved for arbitrary $c>0$. To this end, we use the multiplication formula of Proposition~\ref{prop:product} to derive explicit expressions for the two symmetric components of the weighted product. From these expressions we will show that both preservation properties hold in all degrees if and only if $0<c\leq1$.

\begin{lemma}
\label{lem:components}
Let $c>0$, and let $h=a+ub$ and $g=\tilde a+u\tilde b$ as in~\eqref{eq:decomp} be the symmetric decompositions of homogeneous polynomials of degrees $d$ and $e$,
respectively. Then the symmetric decomposition $\B_c(h,g)=\hat a+u\hat b$ is given by
\begin{align}
 \hat a={}&\B_c(a,\tilde a)+\frac{uv}{c}\Bigl(
       \B_{c+1}(\Delta a,\tilde b)+\B_{c+1}(b,\Delta\tilde a)
       +(1-c)\B_{c+1}(b,\tilde b)\Bigr),
       \label{eq:Acomponent}\\
 \hat b={}&\B_c(a,\tilde b)+\B_c(b,\tilde a)+(u+v)\B_c(b,\tilde b)\notag\\
    &\quad+\frac{uv}{c}\Bigl(
       \B_{c+1}(\Delta b,\tilde b)+\B_{c+1}(b,\Delta\tilde b)\Bigr).
       \label{eq:Bcomponent}
\end{align}
The components $\hat a$ and $\hat b$ have prescribed homogeneous degrees
$d+e$ and $d+e-1$, with zero components understood as in
Section~\ref{sec:transforms}.
\end{lemma}

\begin{proof}
For any polynomial $g$ and integer $j\geq1$, Leibniz's rule gives $\Delta^j(ug)=u\Delta^jg+j\Delta^{j-1}g.$ Since $(c)_{r+1}=c(c+1)_r$, substitution into \eqref{eq:B} and the change of index $r=j-1$ give
\begin{equation}
\begin{aligned}
 \B_c(f,ug)
 &=u\B_c(f,g)+
   \sum_{j\geq1}\frac{(uv)^j}{(j-1)!(c)_j}
       \Delta^jf\,\Delta^{j-1}g\\
 &=u\B_c(f,g)+\frac{uv}{c}
   \sum_{r\geq0}\frac{(uv)^r}{r!(c+1)_r}
       \Delta^{r+1}f\,\Delta^rg\\
 &=u\B_c(f,g)+\frac{uv}{c}\B_{c+1}(\Delta f,g).
\end{aligned}
\label{eq:cross}
\end{equation}
By symmetry in the two arguments, the same identity applies when the factor $u$ occurs in the first argument. Applying Leibniz's rule to both arguments gives
\begin{align*}
 \B_c(ub,u\tilde b)
 ={}&u^2\B_c(b,\tilde b)
  +\frac{u^2v}{c}\Bigl(
     \B_{c+1}(\Delta b,\tilde b)+\B_{c+1}(b,\Delta\tilde b)\Bigr)\\
 &\quad+\sum_{j\geq1}\frac{j^2(uv)^j}{j!(c)_j}
       \Delta^{j-1}b\,\Delta^{j-1}\tilde b.
\end{align*}
For the last sum, the same change of index yields the coefficient
\begin{equation}
 \frac{r+1}{r!(c)_{r+1}}
 =\frac{c+r+1-c}{r!(c)_{r+1}}
 =\frac{1}{r!(c)_r}
   +\frac{1-c}{c\,r!(c+1)_r}.
\end{equation}
Consequently,
\begin{equation}
\begin{aligned}
 &\sum_{j\geq1}\frac{j^2(uv)^j}{j!(c)_j}
       \Delta^{j-1}b\,\Delta^{j-1}\tilde b\\
 &\qquad=uv\sum_{r\geq0}
   \left(\frac{1}{r!(c)_r}
         +\frac{1-c}{c\,r!(c+1)_r}\right)
       (uv)^r\Delta^rb\,\Delta^r\tilde b\\
 &\qquad=uv\B_c(b,\tilde b)+\frac{1-c}{c}uv\B_{c+1}(b,\tilde b).
\end{aligned}
\end{equation}
Combining $u^2+uv=u(u+v)$ therefore gives
\begin{equation}
\begin{aligned}
 \B_c(ub,u\tilde b)
 ={}&u(u+v)\B_c(b,\tilde b)+\frac{1-c}{c}uv\B_{c+1}(b,\tilde b)\\
 &\quad+\frac{u^2v}{c}\Bigl(
       \B_{c+1}(\Delta b,\tilde b)+\B_{c+1}(b,\Delta\tilde b)\Bigr).
\end{aligned}
\label{eq:double-cross}
\end{equation}
Finally, expand
\[
 \B_c(h,g)=\B_c(a,\tilde a)+\B_c(a,u\tilde b)
                 +\B_c(ub,\tilde a)+\B_c(ub,u\tilde b)
\]
and apply \eqref{eq:cross} and \eqref{eq:double-cross}.
Collecting the terms gives \eqref{eq:Acomponent} and
\eqref{eq:Bcomponent}. Since $\Delta$ commutes with interchange
of $u$ and $v$, and $\B_c$ maps symmetric pairs to symmetric
polynomials, every summand of $\hat a$ and $\hat b$ is symmetric.
Their prescribed degrees are $d+e$ and $d+e-1$, respectively.
Uniqueness of the symmetric decomposition completes the proof.
\end{proof}

For the $\gamma$-positive case we record two closure properties
of the cones $\G_d$ defined in Section~\ref{sec:transforms}.
The product assertion is the homogeneous form of the
symmetric-input preservation result in \cite{CX}; its short
proof also supplies the derivative property needed below.

\begin{lemma}
\label{lem:gamma}
For $d,e\in\mathbb N$ and $c>0$,
\[
 \Delta\G_d\subseteq\G_{d-1},\qquad
 \B_c(\G_d,\G_e)\subseteq\G_{d+e}.
\]
\end{lemma}

\begin{proof}
For $0\leq i\leq\lfloor d/2\rfloor$,
\begin{equation}
\begin{aligned}
 \Delta\bigl((uv)^i(u+v)^{d-2i}\bigr)
 ={}&i(uv)^{i-1}(u+v)^{d-2i+1}\\
    &+2(d-2i)(uv)^i(u+v)^{d-2i-1},
\end{aligned}
\end{equation}
where terms with zero scalar coefficient are omitted. Each remaining term is a nonnegative multiple of a $\gamma$-basis element of degree $d-1$, proving the first assertion. For $d=0$, it follows from $\Delta\G_0=\{0\}=\G_{-1}$.
Products of $\gamma$-basis elements are again $\gamma$-basis elements, as is their product with any power of $uv$. Thus every nonzero summand $\frac{(uv)^j}{j!(c)_j}\Delta^jh\,\Delta^jg$ in \eqref{eq:B}, for $h\in\G_d$ and $g\in\G_e$, belongs to $\G_{d+e}$, since $(c)_j>0$. This proves the second assertion. We also note that multiplication by $uv$ and by $u+v$ maps
$\G_d$ into $\G_{d+2}$ and $\G_{d+1}$, respectively.
\end{proof}

\begin{theorem}[Sharp symmetric-decomposition preservation]
\label{thm:sharp}
Fix $c>0$. The following assertions are equivalent:
\begin{enumerate}
 \item $0<c\leq1$.
 \item In every pair of homogeneous degrees, $\B_c$ preserves
       nonnegative symmetric decompositions.
 \item In every pair of homogeneous degrees, $\B_c$ preserves
       $\gamma$-positive symmetric decompositions.
\end{enumerate}
The same sharp range applies to the product
$H_{c,F},H_{c,G}\mapsto H_{c,FG}$, with symmetric
decompositions taken relative to $\deg F$, $\deg G$ and
$\deg F+\deg G$, respectively.
\end{theorem}

\begin{proof}
Suppose $0<c\leq1$. If the symmetric components $a,b,\tilde a,\tilde b$ have nonnegative coefficients, then so do their derivatives under $\Delta$ and their products under $\B_c$ and $\B_{c+1}$. Multiplication by $uv$ and $u+v$ also preserves
nonnegative coefficients. Since $1-c\geq0$, every term in \eqref{eq:Acomponent} and \eqref{eq:Bcomponent} has nonnegative coefficients. This proves the second assertion. If, in addition, $a\in\G_d$, $b\in\G_{d-1}$,
$\tilde a\in\G_e$ and $\tilde b\in\G_{e-1}$, Lemma~\ref{lem:gamma} and the same formulas show that $\hat a\in\G_{d+e}$ and $\hat b\in\G_{d+e-1}$. This proves the third assertion; vanishing components contribute zero throughout. Conversely, suppose $c>1$ and take $h=g=u$. Both inputs have the $\gamma$-positive symmetric decomposition $0+u\cdot1$, whereas
\begin{equation}
 \B_c(u,u)=u^2+\frac{uv}{c}
          =\left(\frac1c-1\right)uv+u(u+v).
\end{equation}
The first symmetric component has a negative coefficient. Hence both preservation assertions fail already in degrees $d=e=1$. The numerator assertions follow from $h_{c,FG}=\B_c(h_{c,F},h_{c,G})$ and the homogenization
convention in Section~\ref{sec:transforms}. The counterexample is realized by $F(k)=G(k)=k/c$, for which $H_{c,F}(t)=H_{c,G}(t)=t$, so the same range is
necessary for polynomial inputs.
\end{proof}

\begin{remark}
\label{rem:positive-constant-sharpness}
The range in Theorem~\ref{thm:sharp} remains sharp if the
input numerators are required to have positive constant terms.
For $c>1$, put $\tau\Def\frac{3c+1}{c-1}>3, \; \; h=g=v+\tau u.$
The decomposition $h=(u+v)+u(\tau-1)$ is $\gamma$-positive.
Since $(\tau+1)/c=\tau-3$, direct calculation gives
\begin{align*}
 \B_c(h,h)
 =v^2+\left(2\tau+\frac{(\tau+1)^2}{c}\right)uv
          +\tau^2u^2
 &=v^2+(\tau^2-3)uv+\tau^2u^2\\
 &=(u-v)^2+u(\tau^2-1)(u+v).
\end{align*}
Thus the first symmetric component is $(u-v)^2$, whose
$uv$-coefficient is $-2$. This example is realized by
\[
 F(k)=G(k)=1+\frac{\tau+1}{c}k,
 \qquad H_{c,F}(t)=H_{c,G}(t)=1+\tau t.
\]
\end{remark}
At $c=1$, the term containing $1-c$ in
\eqref{eq:Acomponent} vanishes, recovering the preservation
result of Br\"and\'en, Ferroni and Jochemko
\cite[Theorem~1.4]{BFJ}. Preservation of interlacing
between the two symmetric components is a further property,
established at $c=1$ in \cite[Theorem~1.5]{BFJ}; its extension
to $0<c<1$ requires an argument beyond coefficient
nonnegativity.

\section{Hyperbolic kernels and differential operators}
\label{sec:kernel}

The homogeneous representation of the preceding section is well suited to studying properties preserved under multiplication. To investigate the location of the zeros themselves, we return to the generating function and consider an alternative
representation motivated by our study of the real-rootedness
of zigzag Eulerian polynomials \cite{TorresZigzag}. In that
work, the observation that the coefficients of the generating
function were given by a polynomial in the summation index
suggested separating the polynomial dependence of the
coefficients from the geometric structure of the series.
Since successive differentiation of an exponential reproduces
successive powers of its exponent, a logarithmic change of
coordinates allows us to encode the polynomial entirely as
a constant-coefficient differential operator acting on the
sum of a geometric series. The advantage of this representation
is that the complexity of the polynomial is transferred to
the order and coefficients of the differential operator,
while the underlying function has an explicitly understood
singularity structure. It is at this point that complex
analysis becomes particularly useful: Cauchy's differentiation
formula allows us to study the contributions of these
singularities to the successive derivatives of the function.
In the zigzag case, the reciprocity of the order polynomial
further suggested a half-integer centering, giving rise to
a hyperbolic secant kernel whose conjugate pairs of poles
provided the oscillatory behavior needed to locate the
central zeros.

Since this construction relies on the polynomial dependence
of the coefficients on the summation index, rather than their
particular combinatorial interpretation, it is natural to
consider its extension to arbitrary polynomial inputs and
positive weights. We therefore seek a corresponding family
of kernels and investigate whether their differential
properties yield more general sufficient conditions for
real-rootedness. We develop this representation below and show how multiplication by linear
factors translates into differential operators acting on the
associated kernel.

\subsection{From the generating function to derivative polynomials}

Multiplication by $k$ in a coefficient sequence corresponds to the Euler
operator $t\partial_t$ on its generating function. Since
$(t\partial_t)t^k=kt^k$, for $F\in\R[k]$ of degree $d$ we have
\begin{equation}
\begin{aligned}
 F(t\partial_t)(1-t)^{-c}
 =F(t\partial_t)\sum_{k\geq0}\frac{(c)_k}{k!}t^k
 =\sum_{k\geq0}\frac{(c)_k}{k!}F(k)t^k
 =\frac{H_{c,F}(t)}{(1-t)^{c+d}}.
\end{aligned}
\end{equation}
The differentiation is justified by local uniform convergence for
$|t|<1$. To study negative real zeros, use the coordinates of
\eqref{eq:log-coordinate}, namely $t=-e^{-z}$,
$\sigma(z)=(1+e^z)^{-1}$ and $D=-d/dz$. Under this substitution,
$t\partial_t=D$, and \eqref{eq:AH} gives
\begin{equation}
 F(D)(1+e^{-z})^{-c}
 =(1+e^{-z})^{-c}\A_c F(\sigma(z)).
\label{eq:uncentered-kernel}
\end{equation}

Equation \eqref{eq:uncentered-kernel} already realizes $F$ as a
constant-coefficient differential operator acting on a kernel. The
identity $1+e^{-z}=e^{-z/2}(2\cosh(z/2))$ suggests removing its
exponential factor to obtain an even kernel. Recalling the kernel $K_c$
from the introduction, we define, for $\alpha\in\R$,
\begin{equation}
 K_c(z)=\frac{1}{(2\cosh(z/2))^c},\qquad
 J_{c,\alpha}(z)\Def\frac{e^{-\alpha z}}{(1+e^{-z})^c}
 =e^{(c/2-\alpha)z}K_c(z).
\label{eq:kernel}
\end{equation}
In particular, $J_{c,c/2}=K_c$. The kernels are nonvanishing and
holomorphic in the simply connected strip $|\operatorname{Im}z|<\pi$,
where $2\cosh(z/2)$ has no zeros. We choose its holomorphic logarithm
real on the real axis to define the power.
The shift $\alpha$ incorporates multiplication by $k+\alpha$ into
differentiation.

\begin{proposition}[Kernel representation]
\label{prop:kernel}
For $c>0$, $\alpha\in\R$ and $F\in\R[k]$,
\begin{align}
 J_{c,\alpha}(z)\A_c F(\sigma(z))
 &=F(D-\alpha)J_{c,\alpha}(z),\label{eq:shiftedkernelidentity}\\
 K_c(z)\A_c F(\sigma(z))
 &=F(D-c/2)K_c(z),\label{eq:kernelidentity}\\
 \frac{D^j J_{c,\alpha}(z)}{J_{c,\alpha}(z)}
 &=\A_c[(k+\alpha)^j](\sigma(z)),\quad j\in\mathbb N.
 \label{eq:kernelpowers}
\end{align}
The identities hold throughout $|\operatorname{Im}z|<\pi$.
\end{proposition}

\begin{proof}
Since $(D-\alpha)(e^{-\alpha z}g)=e^{-\alpha z}Dg$, iteration gives
\begin{align*}
 F(D-\alpha)J_{c,\alpha}(z)
 =e^{-\alpha z}F(D)(1+e^{-z})^{-c}
 =J_{c,\alpha}(z)\A_c F(\sigma(z)),
\end{align*}
by \eqref{eq:uncentered-kernel}, initially for $\operatorname{Re}z>0$.
The identity theorem extends this to the whole strip. Specializing
$\alpha=c/2$ gives \eqref{eq:kernelidentity}, and taking
$F(k)=(k+\alpha)^j$ gives \eqref{eq:kernelpowers}.
\end{proof}
Since $J_{c,\alpha}(s)>0$ for real $s$, the real zeros of
$F(D-\alpha)J_{c,\alpha}$ correspond, with multiplicity, to the negative
zeros of $H_{c,F}$. The kernel representation \eqref{eq:kernelpowers} expresses successive normalized derivatives as polynomials in the interval coordinate $\sigma(z)$. To obtain a simpler recurrence, we observe that this coordinate satisfies $\sigma(-z)=1-\sigma(z)$, so reflection about $z=0$ corresponds to reflection about $\sigma=1/2$. It is therefore natural to center and rescale the interval $[0,1]$ to $[-1,1]$ by setting
$\xi\Def2\sigma(z)-1=-\tanh(z/2).$ The advantage of this substitution is that both the derivative of $\xi$ and the logarithmic derivative of the kernel become polynomials in $\xi$:
\[
D\xi=\frac{1-\xi^2}{2},\qquad
\frac{DJ_{c,\alpha}}{J_{c,\alpha}}
=\alpha-c\sigma
=\frac{2\alpha-c-c\xi}{2}.
\]
Consequently, differentiation preserves expressions of the form $J_{c,\alpha}(z)Q(\xi)$, where $Q$ is a polynomial. This allows us to represent every successive derivative of the kernel by a polynomial recurrence, while the centered coordinate makes its reflection symmetry explicit. Define $Q_j^{(c,\alpha)}(\xi)\Def2^jD^jJ_{c,\alpha}(z)/J_{c,\alpha}(z)$ for $j\in\mathbb N$. Differentiating $D^jJ_{c,\alpha}=2^{-j}J_{c,\alpha}Q_j^{(c,\alpha)}$ and dividing by $2^{-j-1}J_{c,\alpha}$ yields
\begin{equation}
 Q_{j+1}^{(c,\alpha)}=(1-\xi^2)(Q_j^{(c,\alpha)})'
   +(2\alpha-c-c\xi)Q_j^{(c,\alpha)},\qquad Q_0^{(c,\alpha)}=1.
\end{equation}
In particular, $Q_j^{(c,\alpha)}$ is a polynomial of degree $j$:
the leading coefficient is multiplied by $-(c+j)$ at each step,
and hence is $(-1)^j(c)_j$. Equivalently, the Taylor expansion of
the shifted kernel gives, locally at $\tau=0$,
\begin{equation}
 \sum_{j\geq0}\frac{Q_j^{(c,\alpha)}(\xi)}{2^j j!}\tau^j
 =\frac{J_{c,\alpha}(z-\tau)}{J_{c,\alpha}(z)}
 =e^{\alpha\tau}(1-\sigma+\sigma e^\tau)^{-c}.
\end{equation}
The choice $\alpha=c/2$ eliminates the exponential prefactor
in \eqref{eq:kernel}, leaving the even kernel $K_c(z)$.
This corresponds to centering the polynomial input at
$k=-c/2$ and is particularly useful because the reflection
symmetry of the kernel simplifies the derivative polynomial
recurrence. Writing $Q_j^{(c)}\Def Q_j^{(c,c/2)}$, we obtain
\begin{equation}
 Q_{j+1}^{(c)}
 =(1-\xi^2)(Q_j^{(c)})'-c\xi Q_j^{(c)},
 \qquad Q_0^{(c)}=1.
 \label{eq:centeredrec}
\end{equation}
For example, $Q_1^{(c)}=-c\xi$ and
$Q_2^{(c)}=c(c+1)\xi^2-c$. Expanding the input polynomial about
$-c/2$ as $F(k)=\sum_{j=0}^d a_j(k+c/2)^j$, we obtain from
\eqref{eq:kernelidentity} and the definition of $Q_j^{(c)}$
\begin{equation}
 \A_c F\left(\frac{1+\xi}{2}\right)
 =\sum_{j=0}^d a_j\frac{D^jK_c(z)}{K_c(z)}
 =\sum_{j=0}^d\frac{a_j}{2^j}Q_j^{(c)}(\xi).
\label{eq:derivativecombination}
\end{equation}
Thus the zero problem reduces to a finite linear combination of normalized derivatives of one kernel. For $c=1$, \eqref{eq:centeredrec} is the classical recurrence for the hyperbolic secant derivative polynomials; see
\cite{Hoffman,Boyadzhiev}. In particular, specializing \eqref{eq:kernelidentity} to $c=1$, and using the geometric series expansion of $K_1(z)$, we obtain, for $F(0)=0$ and $\operatorname{Re}z>0$, $\sum_{k\geq1}(-1)^{k-1}F(k)e^{-(k+1/2)z}=-F(D-1/2)K_1(z)$, which is precisely the transform used in \cite[Lemma~5.3 and Remark~5.4]{TorresZigzag}. There, the simple poles of $K_1$ at $(2m+1)\pi i$, $m\in\mathbb Z$, supply an oscillation through their contributions to successive derivatives. For positive integer $c$, $K_c$ is meromorphic with poles of order $c$ at the same points; for nonintegral $c$, these points are
branch singularities: near each such point $\zeta$, the kernel is
$(z-\zeta)^{-c}$ times a nonvanishing holomorphic factor. Its logarithmic derivative and normalized derivatives, however, are meromorphic functions of $z$, being polynomial expressions in $\tanh(z/2)$. We shall first exploit
these logarithmic derivatives, so no assumption of integrality on $c$ is needed. We return to the pole-expansion argument in Section~\ref{sec:ordinary}.

\subsection{Linear factors and the interval operator}

Real-rootedness of the individual summands in
\eqref{eq:derivativecombination} does not imply that of their sum.
We begin instead with a single linear factor, for which the kernel
gives an exact first-order operator. Since $D\sigma=\sigma(1-\sigma)$ and
$DJ_{c,\alpha}/J_{c,\alpha}=\alpha-c\sigma$, we have, for $f\in\R[\sigma]$,
\[
 \frac{D\{J_{c,\alpha}(z)f(\sigma(z))\}}{J_{c,\alpha}(z)}
 =(\alpha-c\sigma)f(\sigma)+\sigma(1-\sigma)f'(\sigma).
\]
Define $T_{c,\alpha}:\R[\sigma]\to\R[\sigma]$ by
\begin{equation}
 T_{c,\alpha}f\Def(\alpha-c\sigma)f+\sigma(1-\sigma)f'.
\end{equation}
By \eqref{eq:shiftedkernelidentity} and commutativity of constant-
coefficient differential operators,
\begin{align*}
 J_{c,\alpha}\A_c[(k+\alpha)F](\sigma)
 =D\{F(D-\alpha)J_{c,\alpha}\}
 =D\{J_{c,\alpha}\A_c F(\sigma)\}.
\end{align*}
Dividing by $J_{c,\alpha}$ gives
\begin{equation}
 \A_c[(k+\alpha)F]=T_{c,\alpha}(\A_c F),\qquad
 \A_c F=F(T_{c,0})1.
\label{eq:factor}
\end{equation}
These operators commute for fixed $c$, since $T_{c,\alpha}=T_{c,0}+\alpha I$.
The same formulas follow from $k\fall{k}{j}=\fall{k}{j+1}+j\fall{k}{j}$.
For $f$ of degree $d$,
\begin{equation}
\begin{aligned}
 (T_{c,\alpha}f)(0)&=\alpha f(0),&
 (T_{c,\alpha}f)(1)&=(\alpha-c)f(1),\\
 \lc(T_{c,\alpha}f)&=-(c+d)\lc(f).
\end{aligned}
\label{eq:Tends}
\end{equation}
The coefficient $\sigma(1-\sigma)$ of $f'$ is positive
in $(0,1)$, and the endpoint factors $\alpha$ and
$\alpha-c$ have opposite signs for $0<\alpha<c$.
The resulting root-location property is closely related
to the linear-factor insertion results of Karp and
Vishnyakova \cite[Lemma~1]{KV}, established in the
numerator coordinate. We give the corresponding
interval-coordinate formulation, extending
\cite[Lemma~4.4]{Branden} to the weighted setting,
as it provides the operator framework for our
subsequent analysis of adjacent shifts and
nonnegative linear combinations.

\begin{lemma}[Insertion of a linear factor]
\label{lem:linear}
Let $f$ be a nonzero polynomial with all its zeros in $(0,1)$.
If $0<\alpha<c$, then $T_{c,\alpha}f$ has degree $\deg f+1$ and
all its zeros in $(0,1)$. If the zeros of $f$ are simple, then
those of $T_{c,\alpha}f$ are simple and strictly separated by
the zeros of $f$. The corresponding closed-interval assertion
holds when the zeros of $f$ lie in $[0,1]$ and $0\leq\alpha\leq c$.
\end{lemma}

\begin{proof}
For a nonzero constant $f$, the only zero is $\alpha/c$. Otherwise,
first suppose $f$ has simple zeros $0<r_1<\cdots<r_d<1$.
The values $(T_{c,\alpha}f)(r_i)=r_i(1-r_i)f'(r_i)$ alternate in sign.
Moreover, $f(0)$ and $f'(r_1)$
have opposite signs, whereas $f(1)$ and $f'(r_d)$ have the
same sign. By \eqref{eq:Tends}, the values of $T_{c,\alpha}f$ at
$0$ and $r_1$ have opposite signs, as do its values at $r_d$
and $1$. Thus each of the $d+1$ intervals with endpoints
$0,r_1,\ldots,r_d,1$ contains a zero. Since $\deg T_{c,\alpha}f=d+1$,
these zeros are all simple and
exhaust its degree. The closed-interval assertion follows by
approximating $f$ by polynomials with distinct interior zeros
and $\alpha$ by parameters in $(0,c)$. The leading coefficient
does not vanish in the limit, by \eqref{eq:Tends}. For an input
with only interior zeros and $0<\alpha<c$, the endpoint values
are nonzero, so the limit zeros also lie in $(0,1)$.
\end{proof}

Starting with $\A_c1=1$ and iterating, we see that
$\A_c[\prod_{j=1}^d(k+\alpha_j)]$ has $d$ simple interior zeros when
all $\alpha_j\in(0,c)$. To handle sums of such products, we next
compare their ordered zeros as the shifts vary.

\subsection{Logarithmic derivatives and monotonicity}

Multiplication by a linear factor becomes differentiation of a shifted
kernel, so the new zeros can be studied as level crossings of its
logarithmic derivative. We compute the curvature for an arbitrary
weight $c'>0$, since the next section will also use weight $c-1$.

\begin{lemma}[Logarithmic-derivative curvature]
\label{lem:curvature}
Let $c'>0$, $\beta\in\R$, and let $f$ be a nonzero polynomial of
degree $m$ with zeros $r_1,\ldots,r_m\in(0,1)$, counted with
multiplicity. Put $s_i\Def\log((1-r_i)/r_i)$ and
$\mathcal G(z)\Def J_{c',\beta}(z)f(\sigma(z))$. Away from the real zeros of $\mathcal G$,
the signed logarithmic derivative $L(s)\Def(D\mathcal G)(s)/\mathcal G(s)$ satisfies
\begin{align}
 L(s)&=\beta-\frac {c'}2+\frac{c'+m}{2}\tanh(s/2)
 -\frac12\sum_{i=1}^m\coth\!\left(\frac{s-s_i}{2}\right),
 \label{eq:Rform}\\
 L'(s)&=\frac{c'+m}{4}\sech^2(s/2)
 +\frac14\sum_{i=1}^m\csch^2\!\left(\frac{s-s_i}{2}\right)>0.
 \label{eq:Rderivative}
\end{align}
The limits of $L$ at $-\infty$ and $+\infty$ are $\beta-c'$ and
$\beta$, respectively. At each real pole, $L$ tends to $+\infty$
from the left and to $-\infty$ from the right.
\end{lemma}

\begin{proof}
Since $r_i=\sigma(s_i)$, the hyperbolic subtraction formula gives
\[
 \sigma(s)-r_i
 =-\frac{\sinh((s-s_i)/2)}{2\cosh(s/2)\cosh(s_i/2)}.
\]
Factoring $f$ and using \eqref{eq:kernel} therefore yields, for a
nonzero constant $C_0$,
\begin{equation}
 \mathcal G(s)=C_0 e^{(c'/2-\beta)s}(2\cosh(s/2))^{-(c'+m)}
 \prod_{i=1}^m\sinh\!\left(\frac{s-s_i}{2}\right).
\end{equation}
Taking $D\mathcal G/\mathcal G=-\mathcal G'/\mathcal G$ and differentiating with respect to $s$
gives \eqref{eq:Rform} and \eqref{eq:Rderivative}. The strict
inequality follows from $c'+m>0$. The endpoint limits follow
from those of $\tanh$ and $\coth$. At a zero $s_*$ of multiplicity
$m_*$, the principal part of $L$ is $-m_*/(s-s_*)$, which gives the
asserted one-sided limits.
\end{proof}

Because the shift enters the interval operator additively, varying it
changes the level, not the logarithmic derivative whose crossings
we study.

\begin{lemma}[Monotonicity in a factor]
\label{lem:monotone}
For $\alpha_1,\ldots,\alpha_d\in(0,c)$, each ordered zero of
$\A_c[\prod_{j=1}^d(k+\alpha_j)]$ is a strictly increasing
function of each parameter separately.
\end{lemma}

\begin{proof}
By \eqref{eq:factor}, insert the factor being varied last. Let $f$ be
the transform of the remaining product and $\mathcal G=J_{c,0}f(\sigma)$.
By Lemma~\ref{lem:linear}, $f$ has simple interior zeros. Away from
these zeros,
\[
 \frac{T_{c,\alpha}f(\sigma(s))}{f(\sigma(s))}
 =\alpha+\frac{(D\mathcal G)(s)}{\mathcal G(s)}=\alpha+L(s).
\]
Thus the new zeros are determined by $L(s)=-\alpha$. By
Lemma~\ref{lem:curvature}, $L$ strictly increases on every
interval between successive real poles. Its range on the first
interval is $(-c,+\infty)$, on each interior interval is $\R$,
and on the last interval is $(-\infty,0)$. If $f$ is constant,
its range on the entire real axis is $(-c,0)$.
Consequently, for $0<\alpha<c$, there is exactly one solution
on each complementary interval. None of the poles is a zero
of the new polynomial, since
$T_{c,\alpha}f(r_i)=r_i(1-r_i)f'(r_i)\ne0$.
As $\alpha$ increases, the level $-\alpha$ decreases and every
solution moves strictly to the left in the $s$-coordinate.
Since $\sigma(s)$ is strictly decreasing, each ordered zero
in the interval coordinate increases strictly.
\end{proof}

We can therefore bracket the ordered zeros of a mixed product by
those of the two extreme pure powers. The remaining question is
whether these brackets are disjoint, giving common alternating sign
points for the entire family. We establish this for shifts differing
by one in the next section.

\section{Adjacent kernel shifts and a coefficient cone}
\label{sec:cone}

The preceding section shows that multiplying a polynomial input by an
admissible linear factor preserves real-rootedness of its interval
transform, and that its ordered zeros move monotonically with the
factor's shift. These facts alone do not establish real-rootedness for
a \emph{sum} of such products: even when every summand is real-rooted,
its zeros may occupy different intervals, leaving no common points at
which their signs can be controlled. To obtain such points, we seek two
extreme products whose corresponding zeros lie in separated intervals.
Monotonicity would then place the zeros of every intermediate product
between those extremes.

The appropriate extremes are the pure powers $(k+a)^d$ and
$(k+a+1)^d$. The difference of one between their shifts is not an
arbitrary normalization. It is precisely the shift for which the two
associated kernels combine into a single kernel of lower weight. This
identity allows their derivatives to be compared through one
logarithmic derivative, whose strict monotonicity was established in
Lemma~\ref{lem:curvature}.

\begin{proposition}[Adjacent-shift interlacing]
\label{prop:adjacent}
Let $c>1$, $0<a<c-1$, and $d\geq1$. Denote the ordered zeros in
$(0,1)$ of
\[
 p_-(\sigma)\Def\A_c[(k+a)^d](\sigma),\qquad
 p_+(\sigma)\Def\A_c[(k+a+1)^d](\sigma)
\]
by $r_1^-<\cdots<r_d^-$ and $r_1^+<\cdots<r_d^+$,
respectively. Then all these zeros are simple, and
\begin{equation}
 0<r_1^-<r_1^+<r_2^-<r_2^+<\cdots<r_d^-<r_d^+<1.
 \label{eq:adjacentinterlace}
\end{equation}
\end{proposition}

\begin{proof}
We first express the endpoint kernels in terms of a common function.
From \eqref{eq:kernel},
\begin{equation}
 \widehat J(z)\Def J_{c-1,a}(z)
 =(1+e^{-z})J_{c,a}(z)=J_{c,a}(z)+J_{c,a+1}(z).
\end{equation}
Thus the unit shift cancels one power of the binomial denominator.
Since $D\widehat J/\widehat J=a-(c-1)\sigma(z)$, and since
$J_{c,a}=(1-\sigma)\widehat J$ and $J_{c,a+1}=\sigma\widehat J$, solving for
these two factors gives
\begin{equation}
\begin{aligned}
 J_{c,a}&=\frac{(c-1-a)\widehat J+D\widehat J}{c-1},\\
 J_{c,a+1}&=\frac{a\widehat J-D\widehat J}{c-1}.
\end{aligned}
\label{eq:JH}
\end{equation}
In particular, the two kernels are linear combinations of $\widehat J$ and its first derivative. The same relation persists after any number of differentiations.
Put $g\Def D^d\widehat J$. By \eqref{eq:kernelpowers}, applied with weight $c-1$,
\begin{equation}
 g(z)=\widehat J(z)\A_{c-1}[(k+a)^d](\sigma(z)).
\end{equation}
Because $0<a<c-1$, Lemma~\ref{lem:linear} shows that $g$ has exactly $d$ simple real zeros, say $s_1<\cdots<s_d$ in the logarithmic coordinate. We may therefore apply Lemma~\ref{lem:curvature} to the logarithmic derivative
\[
 L(s)=\frac{(Dg)(s)}{g(s)},\qquad s\notin\{s_1,\ldots,s_d\}.
\]
It is strictly increasing on every complementary interval, with $\lim_{s\to-\infty}L(s)=a-c+1$ and $\lim_{s\to+\infty}L(s)=a.$ At each $s_i$, the value of $L$ tends to $+\infty$ from the left and to $-\infty$ from the right.
Applying $D^d$ to \eqref{eq:JH} now gives
\begin{equation}
\begin{aligned}
 D^dJ_{c,a}&=\frac{(c-1-a)g+Dg}{c-1},\\
 D^dJ_{c,a+1}&=\frac{ag-Dg}{c-1}.
\end{aligned}
\label{eq:adjacent-derivatives}
\end{equation}
The zeros of $g$ are not zeros of either expression, because $Dg(s_i)\neq0$. Away from them, \eqref{eq:adjacent-derivatives} reduces the two zero equations to the level sets
\begin{equation}
 \begin{aligned}
 D^dJ_{c,a}(s)=0&\ \Longleftrightarrow\ L(s)=a-c+1,\\
 D^dJ_{c,a+1}(s)=0&\ \Longleftrightarrow\ L(s)=a.
 \end{aligned}
\end{equation}
The lower level is $a-c+1$, and the higher level is $a$. On $(-\infty,s_1)$, $L$ increases from the lower limiting value to $+\infty$, so it crosses only the higher level. On each $(s_i,s_{i+1})$, it increases from $-\infty$ to $+\infty$, crossing first the lower level and then the higher one. On
$(s_d,\infty)$, it increases from $-\infty$ to the higher limiting value, so it crosses only the lower level. Each crossing is unique and simple because $L'>0$. Finally, \eqref{eq:kernelpowers} identifies these level crossings
with the zeros of $p_-$ and $p_+$, since the corresponding kernels are nonzero on the real axis. The map $s\mapsto\sigma(s)$ is strictly decreasing, so reversing the order of the crossings gives exactly
\eqref{eq:adjacentinterlace} in the interval coordinate.
\end{proof}

The significance of Proposition~\ref{prop:adjacent} is not merely that
two particular polynomials interlace. Each gap
$(r_i^+,r_{i+1}^-)$ lies between successive roots of \emph{both}
extreme polynomials. By Lemma~\ref{lem:monotone}, it will also lie
between successive roots of every product whose individual shifts
belong to $[a,a+1]$. Such gaps provide the common sign points needed
to treat arbitrary nonnegative linear combinations, without assuming
that sums of real-rooted polynomials are real-rooted.

\begin{theorem}[Unit-width coefficient cone]
\label{thm:cone}
Let $c\geq1$, $0\leq a\leq c-1$, and $d\in\mathbb N$. If
$b_0,\ldots,b_d\geq0$ are not all zero, then the polynomial
\begin{equation}
 F(k)=\sum_{j=0}^d b_j(k+a)^j(k+a+1)^{d-j}
 \label{eq:cone}
\end{equation}
has degree $d$, and $\A_cF$ has all $d$ zeros, counted with
multiplicity, in $[0,1]$. Consequently, $H_{c,F}$ has only real and
nonpositive zeros. If $c>1$ and $0<a<c-1$, the $d$ zeros of
$\A_cF$ are simple and lie in $(0,1)$.
\end{theorem}

\begin{proof}
Each basis polynomial in \eqref{eq:cone} is monic of degree $d$. Hence $F$ has leading coefficient $\sum_{j=0}^d b_j>0$ and degree $d$. The assertion for $d=0$ is immediate. Assume first that $c>1$ and $0<a<c-1$. For $0\leq j\leq d$ put $p_j(\sigma)\Def\A_c[(k+a)^j(k+a+1)^{d-j}](\sigma).$
Every factor appearing in $p_j$ has its shift in
$[a,a+1]\subset(0,c)$, so Lemma~\ref{lem:linear} gives $d$
simple roots in $(0,1)$. Write $r_i(p_j)$ for its $i$th ordered
root. Varying the factors one at a time and applying
Lemma~\ref{lem:monotone}, we obtain
\begin{equation}
 r_i^-\leq r_i(p_j)\leq r_i^+,
 \qquad 1\leq i\leq d,\quad 0\leq j\leq d.
\end{equation}
Proposition~\ref{prop:adjacent} shows that these brackets are pairwise disjoint. Choose points $\sigma_i\in(r_i^+,r_{i+1}^-)$ for $1 \leq i < d$, and set $\sigma_0\Def0$ and $\sigma_d\Def1$. For every $j$, exactly $i$ roots of $p_j$ lie to the left of $\sigma_i$. Its leading coefficient is $(-1)^d(c)_d$, by
\eqref{eq:endpoints}, so its signs at these common points are
\begin{equation}
 (-1)^i p_j(\sigma_i)>0,
 \qquad 0\leq i,j\leq d.
 \label{eq:common-signs}
\end{equation}

Because $\A_cF=\sum_{j=0}^d b_jp_j$ with $b_j\geq0$ not all zero, \eqref{eq:common-signs} gives $(-1)^i\A_cF(\sigma_i)=\sum_{j=0}^d b_j(-1)^ip_j(\sigma_i)>0$. Thus $\A_cF$ changes sign across each of the $d$ disjoint intervals $(\sigma_{i-1},\sigma_i)$. Since its degree is $d$, by
\eqref{eq:endpoints}, each interval contains exactly one simple root, and these exhaust its zeros. For fixed $c>1$ and $a\in\{0,c-1\}$, take a sequence of shifts $a_n\in(0,c-1)$ tending to $a$. The corresponding transformed polynomials converge coefficientwise. Their leading coefficients
remain $(-1)^d(c)_d\sum_jb_j\neq0$, so continuity of roots gives $d$ zeros in the closed interval $[0,1]$. Finally, when $c=1$, necessarily $a=0$. Take $c_n>1$ with $c_n\downarrow1$ and $a_n=(c_n-1)/2$, and apply the same argument to the corresponding polynomials and transforms. Continuity of $\A_c$ on every fixed degree space, together with the nonvanishing leading coefficient, again gives all $d$ roots in $[0,1]$. The assertion concerning $H_{c,F}$ follows from the change of coordinates \eqref{eq:AH}. In the endpoint cases a root of $\A_cF$ at $\sigma=1$ may reduce the degree of $H_{c,F}$, according to \eqref{eq:inverse-AH}; it creates no nonreal zero.
\end{proof}

The nonnegative coefficients in \eqref{eq:cone} are essential.
This theorem controls sums precisely because the summands have
\emph{common} alternating sign points; it does not invoke a general
closure property for sums of real-rooted polynomials. Moreover, its
weight restriction is genuine. At $c=1$ and $a=0$ the conclusion
recovers the real-rootedness implication of
\cite[Theorem~4.2]{Branden}. By contrast, for $0<c<1$ and
$F(k)=k^2+(k+1)^2$, the polynomial belongs to the corresponding
nonnegative coefficient cone with $a=0$, but
\begin{equation}
 (\E_cF)(x)=1+4cx+2c(c+1)x^2,
 \qquad\operatorname{disc}(\E_cF)=8c(c-1)<0.
\end{equation}
Thus the same conclusion fails already in degree two below $c=1$.
For integer $c\geq1$, the unshifted case also follows from the
ordinary transform and Wagner's theorem, since
\[
 \frac{(c)_k}{k!}=\binom{k+c-1}{c-1},\qquad
 H_{c,F}=H_{1,\binom{k+c-1}{c-1}F},
\]
and the ordinary numerator of $\binom{k+c-1}{c-1}$ is $1$. The kernel argument additionally handles noninteger $c$ and the continuum of admissible shifts $a$. The coefficient cone provides a sufficient condition for
real-rootedness without imposing any condition on the zeros of the
input polynomial itself. In the next section we use this freedom in
the reverse direction: for a fixed polynomial that is positive on the
real line, we show that multiplication by a sufficiently high power
of an admissible linear factor places it in the cone. That converts
the preceding root-location theorem into a restoration result.

\section{Quantitative collective absorption}
\label{sec:absorption}

The coefficient cone of Theorem~\ref{thm:cone} gives a sufficient
condition for real-rootedness, but it is not phrased in terms of the
zeros of the input polynomial. This makes it possible to reverse the
question: rather than asking whether multiplication preserves existing
real zeros, can multiplication force an arbitrary input into that cone?
The answer is affirmative for polynomials that are strictly positive
on the real line. The essential observation is that the cone basis
already supplies the two affine coordinates in which the required
coefficient positivity can be produced.

Indeed, choose a shift $a$ permitted by Theorem~\ref{thm:cone} and
write $x=k+a$, $y=k+a+1$. If $a<\gamma<a+1$, then
\begin{equation}
 k+\gamma=\omega_0 x+\omega_1 y,\qquad
 \omega_0\Def a+1-\gamma>0,\quad \omega_1\Def\gamma-a>0,\quad \omega_0+\omega_1=1.
\end{equation}
Thus adjoining $(k+\gamma)^N$ amounts to multiplying a homogeneous
form by a power of a linear form with positive coefficients. P\'olya's
positivity theorem says that such multiplication eventually makes all
coefficients positive, provided the homogeneous form is strictly
positive on the nonnegative unit simplex. We record a quantitative
version, with a short proof, to obtain an explicit threshold for $N$.

\begin{lemma}[Quantitative P\'olya positivity]
\label{lem:polya}
Let $d\geq1$ and let
\[
 \Phi(X,Y)=\sum_{i=0}^d\binom di f_iX^iY^{d-i},\qquad
 \lambda\Def\min_{\substack{X,Y\geq0\\X+Y=1}}\Phi(X,Y)>0,
 \qquad \|f\|_\infty\Def\max_{0\leq i\leq d}|f_i|.
\]
If $N\in\mathbb N$ satisfies
\begin{equation}
 n=N+d>\frac{\|f\|_\infty d(d-1)}{\lambda},
 \label{eq:polyabound}
\end{equation}
then every coefficient of $(X+Y)^N\Phi(X,Y)$ is strictly positive.
\end{lemma}

\begin{proof}
For $0\leq j\leq n$, expanding the product and dividing the
coefficient of $X^jY^{n-j}$ by $\binom nj$ gives
\begin{equation}
\begin{aligned}
 \frac{[X^jY^{n-j}](X+Y)^N\Phi(X,Y)}{\binom nj}
 =\sum_{i=0}^d f_i
   \frac{\binom di\binom{n-d}{j-i}}{\binom nj}
 =\sum_{i=0}^d f_i
   \frac{\binom ji\binom{n-j}{d-i}}{\binom nd}.
\end{aligned}
\label{eq:polya-coeff}
\end{equation}
As usual, binomial coefficients outside their natural ranges are zero.
The last expression is $\mathbb E f_V$, the expected value of the
coefficient $f_i$ at the random index $i=V$, where $V$ is the number of
marked objects in a uniformly chosen sample of $d$ distinct objects
from a population of $n$ objects, of which $j$ are marked. On the
other hand, the binomial expansion gives
\[
 \Phi(j/n,1-j/n)=\mathbb E f_U,
 \qquad U\sim\operatorname{Binomial}(d,j/n),
\]
where $U$ is the number of marked objects in $d$ independent draws
with replacement.

To couple the two samples, first draw with replacement. If all $d$
indices are distinct, retain them; otherwise draw a fresh sample
without replacement. Conditional on having distinct indices, the
original sample is uniform without replacement, so the resulting
sample has the required distribution. A repeated index occurs with
probability at most $\binom d2/n$ by the union bound. Since
$|f_i|\leq\|f\|_\infty$, the coupling yields
\[
 \bigl|\mathbb E f_V-\mathbb E f_U\bigr|
 \leq 2\|f\|_\infty\frac{\binom d2}{n}
 =\frac{\|f\|_\infty d(d-1)}n<\lambda.
\]
Thus the expression in \eqref{eq:polya-coeff} is at least
$\Phi(j/n,1-j/n)-\|f\|_\infty d(d-1)/n>0$ for every $j$, proving the assertion.
\end{proof}

The bound is deliberately elementary. Powers and Reznick
\cite{PR,PRcorners} give the stronger sufficient condition
$N+d>\|f\|_\infty d(d-1)/(2\lambda)$ with the same normalized
coefficient norm. Either bound may be used below; we retain
\eqref{eq:polyabound} so the argument is self-contained. This is
P\'olya's theorem on positivity of homogeneous forms, rather than
the P\'olya frequency condition recalled in Section~\ref{sec:transforms}.

To apply the lemma, we must turn positivity of a univariate input into
positivity of a homogeneous form on a simplex. The affine coordinates
$x=k+a$ and $y=k+a+1$ satisfy $y-x=1$ and
$k=(a+1)x-ay$. Homogenizing with respect to $y-x$ therefore produces
a form that agrees with the original input on this affine line. Its
positivity away from the line is ensured by the even degree and
positive leading coefficient of a polynomial that is strictly positive
on the whole real axis.

\begin{theorem}[Collective absorption]
\label{thm:absorb}
Let $c\geq1$, $0<\gamma<c$, and let $W\in\R[k]$ satisfy
$W>0$ on $\R$. There exists $N_0\in\mathbb N$ such
that for every integer $N\geq N_0$ the polynomial
\[
 \A_c[(k+\gamma)^NW(k)]
\]
has all its zeros in $(0,1)$. Equivalently,
$H_{c,(k+\gamma)^NW}$ has only strictly negative real zeros.
For $c>1$ these zeros are also simple. If $W$ is constant, one may take $N_0=0$. Otherwise let
$d=\deg W$ and choose
\begin{equation}
 a\in[0,c-1]\cap(\gamma-1,\gamma),\qquad
 \omega_0=a+1-\gamma,\qquad \omega_1=\gamma-a.
 \label{eq:achoice}
\end{equation}
Writing $W(k)=\sum_{j=0}^d w_jk^j$, define
\begin{align}
 \Phi(x,y)
 &\Def\sum_{j=0}^d w_j\bigl((a+1)x-ay\bigr)^j(y-x)^{d-j},
 \label{eq:homP}\\
 \widetilde\Phi(X,Y)
 &\Def\Phi(X/\omega_0,Y/\omega_1)
   =\sum_{i=0}^d\binom di\widetilde f_iX^iY^{d-i}.
\end{align}
Set $\widetilde\lambda \Def\min_{\substack{X,Y\geq0\\X+Y=1}}\widetilde\Phi(X,Y)$ and $\|\widetilde f\|_\infty\Def\max_{0\leq i\leq d}|\widetilde f_i|.$ Then $\widetilde\lambda>0$, and a sufficient choice is
\begin{equation}
 N_0\Def\max\left\{0,
 \left\lfloor\frac{\|\widetilde f\|_\infty d(d-1)}{\widetilde\lambda}\right\rfloor
 +1-d\right\}.
 \label{eq:N0}
\end{equation}
\end{theorem}

\begin{proof}
The constant case follows from Lemma~\ref{lem:linear}, starting with
$\A_c1=1$. Suppose $W$ is nonconstant; strict positivity on $\R$
then implies that $d$ is even and $w_d=\lc(W)>0$. First, the interval in \eqref{eq:achoice} is nonempty. If $c=1$, take $a=0$, which is allowed because $0<\gamma<1$. For $c>1$, put
\[
 a_-\Def\max\{0,\gamma-1\},\qquad
 a_+\Def\min\{c-1,\gamma\}.
\]
The inequalities $c>1$ and $0<\gamma<c$ imply $a_-<a_+$, so the admissible interval contains an interior point of $(0,c-1)$. For any choice of $a$ satisfying \eqref{eq:achoice}, we have $\omega_0,\omega_1>0$ and
$\omega_0+\omega_1=1$. We fix such a choice of $a$ throughout the coefficient calculation below.

We next verify the positivity required by Lemma~\ref{lem:polya}.
For $x,y\geq0$, not both zero, and $x\neq y$,
\begin{equation}
 \Phi(x,y)
 =(y-x)^dW\left(\frac{(a+1)x-ay}{y-x}\right)>0,
\end{equation}
since $d$ is even and $W$ is positive on $\R$. On the diagonal $x=y>0$, the polynomial expression \eqref{eq:homP} reduces to $\Phi(x,x)=w_dx^d>0;$ only the term of degree $j=d$ survives. Hence $\Phi$ is strictly positive on the nonnegative quadrant away from the origin. Since $\omega_0,\omega_1>0$, the same is true of $\widetilde\Phi$, so compactness of the nonnegative unit simplex gives $\widetilde\lambda>0$. For $N\geq N_0$, equations \eqref{eq:N0} and \eqref{eq:polyabound} imply that every coefficient of
$(X+Y)^N\widetilde\Phi(X,Y)$ is positive. Substituting $X=\omega_0x$ and $Y=\omega_1y$ preserves strict positivity of all coefficients and yields
\begin{equation}
 (\omega_0x+\omega_1y)^N\Phi(x,y)
 =\sum_{j=0}^{N+d}b_jx^jy^{N+d-j},\qquad b_j>0.
 \label{eq:absorbed-form}
\end{equation}
Finally, substitute $x=k+a$ and $y=k+a+1$. The identities
\[
 y-x=1,\qquad (a+1)x-ay=k,\qquad \omega_0x+\omega_1y=k+\gamma
\]
turn \eqref{eq:absorbed-form} into
\begin{equation}
 (k+\gamma)^NW(k)
 =\sum_{j=0}^{N+d}b_j(k+a)^j(k+a+1)^{N+d-j},\qquad b_j>0.
\end{equation}
Thus the augmented input belongs to the coefficient cone of
Theorem~\ref{thm:cone}, which places all $N+d$ zeros of its
interval transform in $[0,1]$. For $c>1$, if $0<a<c-1$,
the strict assertion of that theorem gives simple interior
zeros. If $a\in\{0,c-1\}$, observe that, for fixed $N$,
the coefficients $b_j$ in \eqref{eq:absorbed-form}
depend continuously on $a$, since $\omega_0$, $\omega_1$
and the coefficients of $\Phi$ are polynomial functions
of $a$. As every $b_j$ is strictly positive, this
positivity persists under a sufficiently small
perturbation of $a$. We may therefore choose a nearby
shift in $(0,c-1)\cap(\gamma-1,\gamma)$ without changing
the augmented input $(k+\gamma)^NW(k)$. The strict
assertion of Theorem~\ref{thm:cone} again yields simple
interior zeros. For $c=1$, the endpoint identities
\eqref{eq:endpoints} give
\[
 \A_c[(k+\gamma)^NW](0)=\gamma^NW(0)\neq0,\qquad
 \A_c[(k+\gamma)^NW](1)=(\gamma-c)^NW(-c)\neq0.
\]
Hence the zeros are interior also in this case. The change of
coordinates \eqref{eq:AH} gives the assertion for the numerator.
\end{proof}

A polynomial need not be strictly positive on the real line for this
argument to apply after its admissible real factors have been removed.
In particular, every nonreal conjugate pair contributes a positive
quadratic factor. We obtain the following useful extension without a
new coefficient calculation.

\begin{corollary}\label{cor:realroots}
Let $c\geq1$ and $0<\gamma<c$. Suppose $R\in\R[k]$ has positive
leading coefficient and all its real zeros lie in $[-c,0]$.
Then $H_{c,(k+\gamma)^NR}$ has only real and nonpositive zeros
for every sufficiently large integer $N$. The threshold
\eqref{eq:N0} need only be computed from the product of the
nonreal conjugate-pair factors. If $R$ has no nonreal zeros,
one may take $N_0=0$.
\end{corollary}

\begin{proof}
Factor
\[
 R(k)=\lc(R)\prod_{i=1}^m(k+\alpha_i)\,W(k),\qquad
 0\leq\alpha_i\leq c,
\]
where $W$ is the monic product of the nonreal conjugate-pair factors.
Each such factor has the form $(k-x_0)^2+y_0^2$ with real $x_0$ and
$y_0\neq0$, so $W>0$ on $\R$. Apply
Theorem~\ref{thm:absorb} to $(k+\gamma)^NW(k)$, then insert the
factors $k+\alpha_i$ one by one using \eqref{eq:factor} and the
closed-interval part of Lemma~\ref{lem:linear}. All resulting interval
zeros lie in $[0,1]$, and \eqref{eq:AH} transfers them to the
nonpositive real axis. When $W=1$, no absorption step is required.
\end{proof}

The preceding theorem is quantitative, but its hypothesis of
positivity on the whole real line is restrictive. An input may fail
that hypothesis while its ordinary Euler numerator still has
nonnegative coefficients; Ehrhart polynomials provide an important
source of such inputs. In the next section we specialize to $c=1$
and return to the singularities of the kernel. There we combine
conjugate-pole estimates in the central region with real-axis
sign estimates in both tails, obtaining an eventual
real-rootedness result under the weaker numerator condition.

\section{Two tails and eventual ordinary real-rootedness}
\label{sec:ordinary}

Theorem~\ref{thm:absorb} restores real-rootedness by placing a sufficiently
large product inside the coefficient cone. That argument requires a factor
strictly positive on the entire real line. For an ordinary Euler numerator,
a weaker and more natural hypothesis is available: nonnegativity of its
coefficients. We now show that this condition alone suffices for eventual
\emph{simple} negative zeros, even when the input polynomial has real zeros
outside the admissible interval.

This is where the singularity structure motivating Section~\ref{sec:kernel}
becomes indispensable. The differential representation still encodes the input
polynomial, but we now use its kernel in two distinct ways. The nearest
conjugate poles give alternating signs in the central region, while two
positive coefficient sequences---the original and a reflected one---give
alternating signs at explicit points in the two tails. An exact degree
calculation then joins the three regions and excludes all nonreal zeros.

\begin{theorem}[Eventual ordinary restoration]\label{thm:universal}
Let $R\in\R[k]$ have degree $d\geq0$ and suppose that
$h(t)\Def H_{1,R}(t)$ has nonnegative coefficients and $h(0)>0$.
For a fixed $0<\gamma\leq1$ put, as in \eqref{eq:restoration-notation}
with $c=1$,
\begin{equation}\label{eq:HN-def}
 H_N(t)=H_{1,(k+\gamma)^N R}(t),\qquad n=N+d.
\end{equation}
Then $H_N$ has only simple, strictly negative zeros for all sufficiently
large integers $N$. More precisely, if $q\Def\deg h$, $r\Def d-q$, and
\begin{equation}\label{eq:rgamma}
 r_\gamma\Def\begin{cases}r,&0<\gamma<1,\\\max\{r,1\},&\gamma=1,\end{cases}
\end{equation}
then $\deg H_N=n-r_\gamma$ for every $N\geq1$. A sufficient threshold for
$N$ is given in \eqref{eq:universal-threshold} below.
\end{theorem}

\subsection{The two coefficient sequences and the degree}

Write $h(t)=\sum_{i=0}^{q}h_it^i$, so that $h_0,h_q>0$, $h_i\geq0$,
and $q\leq d$. Comparing coefficients in the ordinary Euler series and
using $\binom{-x}{d}=(-1)^d\binom{x+d-1}{d}$ gives the polynomial identities
\begin{equation}\label{eq:two-sequences}
\begin{aligned}
 R(k)&=\sum_{i=0}^q h_i\binom{k+d-i}{d},\\
 R^-(k)\Def(-1)^dR(-1-k)&=\sum_{i=0}^q h_i\binom{k+i}{d}.
\end{aligned}
\end{equation}
Indeed, for $k\in\mathbb N$, the coefficient of $t^k$ in
$h(t)/(1-t)^{d+1}$ is the first sum. Terms with $i>k$ vanish
because $0\leq k+d-i<d$, so the identity holds at all nonnegative
integers and hence as a polynomial identity; substituting $-1-k$
gives the second identity. These formulas imply
\begin{equation}\label{eq:positive-samples}
\begin{gathered}
 R(k)>0\quad(k\geq0),\qquad
 R^-(k)=0\quad(0\leq k<r),\qquad
 R^-(k)>0\quad(k\geq r),\\
 \lc(R)=\lc(R^-)=h(1)/d!>0.
\end{gathered}
\end{equation}
For the reflected sequence, the first positive term at $k=r$ comes
from $i=q$. This is the discrete positivity that will replace global
positivity on $\R$. For completeness, applying $t\partial_t+\gamma$ to the generating function in \eqref{eq:HN-def} gives the recurrence
\begin{equation}
 H_{N+1}=\bigl[\gamma+(N+d+1-\gamma)t\bigr]H_N
                   +t(1-t)H_N'.
\end{equation}
If $H_N=\sum_jh_{N,j}t^j$ (so that $h_{0,j}=h_j$), the recurrence gives
$h_{N+1,j}=(j+\gamma)h_{N,j}+(N+d+2-\gamma-j)h_{N,j-1}$. Since $\deg H_N\leq n$
and $0<\gamma\leq1$, these multipliers are nonnegative on all
potentially nonzero terms. Hence $H_N$ has nonnegative coefficients
and $H_N(0)=\gamma^NR(0)>0$ for all $N$. This alone does not locate
its zeros; it supplies the required signs of the two tail series. To expose the analytic structure, retain $D=-d/dz$ and take the shifted kernel already defined in \eqref{eq:kernel}, $f_\gamma(z)\Def J_{1,\gamma}(z)=\frac{e^{-\gamma z}}{1+e^{-z}}.$ For $\Re z>0$, the geometric expansion and its differentiated versions are locally uniformly convergent. Define
\begin{equation}
 \mathcal F_N(z)\Def R(D-\gamma)D^Nf_\gamma(z).
\end{equation}
On each term $e^{-(k+\gamma)z}$, the operator $D-\gamma$ multiplies
by $k$. Consequently,
\begin{equation}\label{eq:FN-forward}
\begin{aligned}
 \mathcal F_N(z)
 =\sum_{k\geq0}(-1)^kR(k)(k+\gamma)^N e^{-(k+\gamma)z}
 &=\frac{e^{-\gamma z}H_N(-e^{-z})}{(1+e^{-z})^{n+1}}.
\end{aligned}
\end{equation}
The identity extends meromorphically to the plane. Its prefactor is
positive for real $z$, and $s\mapsto-e^{-s}$ maps $\R$ increasingly
onto $(-\infty,0)$. Thus the negative zeros of $H_N$ are exactly
the real zeros of $\mathcal F_N$, with multiplicities preserved. There is no need to assume a reciprocal numerator for the opposite
tail. The kernel itself satisfies
$f_\gamma(-z)=f_{1-\gamma}(z)$; reflection anticommutes with $D$.
Substituting $R^-(k)=(-1)^dR(-1-k)$ therefore yields, for $s>0$,
\begin{equation}\label{eq:FN-reverse}
 \mathcal F_N(-s)=(-1)^n\sum_{k\geq0}(-1)^k
 R^-(k)(k+1-\gamma)^N e^{-(k+1-\gamma)s}.
\end{equation}
For $\gamma<1$ the first nonzero index is $k=r$. For $\gamma=1$,
if $r=0$ the $k=0$ term vanishes for $N\geq1$, and the first
surviving index is $1$; otherwise it is $r$. This explains
$r_\gamma$ in \eqref{eq:rgamma}, and ensures
$r_\gamma+1-\gamma>0$.

\begin{lemma}[Exact degree]\label{lem:degree}
For $N\geq1$,
\begin{equation}
 \deg H_N=n-r_\gamma,\qquad
 \lc(H_N)=R^-(r_\gamma)(r_\gamma+1-\gamma)^N>0.
\end{equation}
\end{lemma}
\begin{proof}
As $s\to+\infty$, the first nonzero term in
\eqref{eq:FN-reverse} is asymptotic to
$(-1)^{n+r_\gamma}R^-(r_\gamma)(r_\gamma+1-\gamma)^N
 e^{-(r_\gamma+1-\gamma)s}$.
If $m=\deg H_N$, the second expression in
\eqref{eq:FN-forward}, evaluated at $z=-s$, is instead asymptotic to
$(-1)^m\lc(H_N) e^{(\gamma+m-n-1)s}$. Equality of exponents gives
$m=n-r_\gamma$; the signs agree because $m\equiv n+r_\gamma
\pmod2$. Equality of the leading constants gives the formula for $\lc(H_N)$.
\end{proof}

\subsection{Conjugate poles and central signs}

The kernel $f_\gamma$ is meromorphic, with simple poles at
$\pm i\beta_j$, $\beta_j\Def(2j+1)\pi$ ($j\geq0$), and residues
$e^{\mp i\gamma\beta_j}$, respectively. For $s\in\R$ write
\begin{equation}\label{eq:pole-geometry}
 \varrho_j(s)\Def\sqrt{s^2+\beta_j^2},\qquad
 \theta_j(s)\Def\arg(s+i\beta_j)\in(0,\pi).
\end{equation}
Thus $s=\pi\cot\theta_0(s)$. The displacement from a pole gives
both a distance, which controls the magnitude of a high derivative,
and an angle, which controls its sign. The same mechanism supplied
the central oscillation for zigzag Eulerian polynomials
\cite{TorresZigzag}; here its phase also records the shift $\gamma$.

\begin{lemma}[Differentiated pole expansion]\label{lem:poles}
For $0\leq\gamma\leq1$, $m\geq1$, and real $s$,
\begin{equation}\label{eq:pole-series}
 D^mf_\gamma(s)=2m!\sum_{j\geq0}
 \frac{\cos((m+1)\theta_j(s)-\gamma\beta_j)}{\varrho_j(s)^{m+1}}.
\end{equation}
The sum is absolutely convergent, locally uniformly in $s$.
\end{lemma}
\begin{proof}
Integrate $f_\gamma(z)/(z-s)^{m+1}$ over the square
$|\Re z|,|\Im z|\leq \Omega_M$, where $\Omega_M=2M\pi>|s|$.
No kernel pole lies on the boundary. On its horizontal sides,
$|f_\gamma(x\pm i\Omega_M)|=e^{-\gamma x}/(1+e^{-x})\leq1$.
On its vertical sides, the reverse triangle inequality gives
\[
 |f_\gamma(\Omega_M+iy)|\leq\frac{e^{-\gamma \Omega_M}}{1-e^{-\Omega_M}},
 \qquad
 |f_\gamma(-\Omega_M+iy)|\leq
 \frac{e^{-(1-\gamma)\Omega_M}}{1-e^{-\Omega_M}}.
\]
Both are at most $2$ for $M\geq1$. Since the perimeter is $8\Omega_M$ and $|z-s|\geq \Omega_M-|s|$, the contour integral has absolute value at most $\frac{8\Omega_M}{\pi(\Omega_M-|s|)^{m+1}}\longrightarrow0.$ The residue at $z=s$ equals $f_\gamma^{(m)}(s)/m!$; the residues at $\pm i\beta_j$ are
$e^{\mp i\gamma\beta_j}/(\pm i\beta_j-s)^{m+1}$. Letting $M\to\infty$, moving the pole residues to the other side and using $D^m=(-1)^m\partial_s^m$, we obtain
\[
 D^mf_\gamma(s)=m!\sum_{j\geq0}\left(
 \frac{e^{-i\gamma\beta_j}}{(s-i\beta_j)^{m+1}}
 +\frac{e^{i\gamma\beta_j}}{(s+i\beta_j)^{m+1}}\right).
\]
The paired summands are conjugates and give \eqref{eq:pole-series}.
Their absolute values are $O(j^{-m-1})$, uniformly for $s$ in a
compact real interval, establishing the asserted convergence.
\end{proof}

We next choose reference points at extrema of the nearest-pole
oscillation. The central points must not approach the ends too
quickly: at a distance of order $\sqrt N$ from the origin in the
logarithmic coordinate, the principal pole pair remains separated
from all others, while the fixed lower derivatives of $R$ contribute
only a vanishing correction. Expanding $R$ about $-\gamma$, as in \eqref{eq:derivativecombination}
but now with shift $\gamma$, write
\begin{equation}
 R(k)=\sum_{i=0}^d a_i(k+\gamma)^i,
 \qquad a_d=\lc(R)>0.
\end{equation}
We use deliberately nonoptimal constants
in order to keep a fixed sign margin. The central grid has a leading
pole-distance scale of $4N$; the two size conditions below absorb the
finite-size corrections into the slightly larger window $\varrho_0^2<5N$.
Within that window, the farther poles contribute less than $1/3$ of
the principal amplitude. It remains to see how large the lower-order
terms $a_iD^{N+i}f_\gamma$, $i<d$, can be relative to the leading one.
Lowering the order of differentiation by one costs a factor of at most
about $\varrho_0/(N+1)\leq\sqrt{5N}/(N+1)$, so the term $\mu$ steps below
the top is suppressed by roughly the $\mu$th power of this ratio. We
record the resulting error exactly as it will appear in the proof of
Proposition~\ref{prop:central}:
\begin{equation}\label{eq:lower-error}
 \mathcal E_R(N)\Def\frac43\sum_{\mu=1}^d
 \left|\frac{a_{d-\mu}}{a_d}\right|
 \left(\frac{\sqrt{5N}}{N+1}\right)^{\mu},
\end{equation}
with $\mathcal E_R\equiv0$ when $d=0$. Since $N/(N+1)^2$ has derivative
$(1-N)/(N+1)^3\leq0$ for $N\geq1$, the ratio $\sqrt{5N}/(N+1)$ decreases,
and so $\mathcal E_R(N)$ is nonincreasing and tends to zero. We may
therefore set
\begin{equation}
 N_{\rm cen}\Def\min\left\{N\geq\max\{40,16(d+1)\}:\
 \mathcal E_R(N)<\tfrac13\right\},
\end{equation}
and then $\mathcal E_R(N)<1/3$ for every $N\geq N_{\rm cen}$, not only at
the minimum. The number $40$ is only a convenient bound exceeding
$4\pi^2$; none of these constants is intended to be sharp.

For clarity, to write this in closed-form put
$C_R\Def\sum_{i=0}^{d-1}|a_i/a_d|$. For $N\geq3$ we have
$\sqrt{5N}/(N+1)<\sqrt{5/N}<1$, so each power in \eqref{eq:lower-error}
is at most the first, and $\mathcal E_R(N)\leq\frac43C_R\sqrt{5/N}$. The
right side is below $1/3$ once $N>80C_R^2$, which gives
\begin{equation}
 N_{\rm cen}\leq\max\left\{40,16(d+1),\lfloor80C_R^2\rfloor+1\right\}.
\end{equation}
This bound is far cruder than $N_{\rm cen}$ itself, because it charges
every lower-order coefficient at the rate $N^{-1/2}$ of the first
correction rather than at its own rate $N^{-\mu/2}$. For the input with
$h(t)=1+t^6$ and $d=6$, with $\gamma=1$, the closed form gives about
$5\times10^8$, whereas $N_{\rm cen}=4610$. Returning to the expansion of $R$ about $-\gamma$, we obtain the exact differential representation
\begin{equation}\label{eq:FN-derivatives}
 \mathcal F_N(z)=\sum_{i=0}^d a_iD^{N+i}f_\gamma(z).
\end{equation}

\begin{proposition}[Uniform central signs]\label{prop:central}
If $N\geq N_{\rm cen}$, $n=N+d$, and
$\nu\Def\lfloor\sqrt N/2\rfloor$, define
\begin{equation}\label{eq:central-grid}
 \vartheta_p\Def\frac{(p+\gamma)\pi}{n+1},\qquad
 s_p\Def\pi\cot\vartheta_p,\qquad \nu+1\leq p\leq n-\nu-1.
\end{equation}
Then these points decrease strictly with $p$ and satisfy
\begin{equation}\label{eq:central-sign}
 (-1)^p\frac{\varrho_0(s_p)^{n+1}}{2a_dn!}\mathcal F_N(s_p)>
 \frac13.
\end{equation}
\end{proposition}
\begin{proof}
Write $\delta_p\Def\min(\vartheta_p,\pi-\vartheta_p)$.
Both endpoint angular distances are at least
$(\nu+1)\pi/(n+1)$, since $0<\gamma\leq1$. As
$\cot\delta_p\leq1/\delta_p$ and $\nu+1>\sqrt N/2$,
\begin{equation}
\begin{aligned}
 \varrho_0(s_p)^2
 &\leq\frac{(n+1)^2}{(\nu+1)^2}+\pi^2
 <\frac{4(N+d+1)^2}{N}+\pi^2\\
 &=4N+8(d+1)+\frac{4(d+1)^2}{N}+\pi^2<5N.
\end{aligned}
\end{equation}
The last inequality follows from $N\geq16(d+1)$ and $N\geq40>4\pi^2$; the terms after $4N$ are bounded by $N/2$, $N/64$, and $N/4$, respectively. For $m\geq N$ and any $s$ satisfying $\varrho_0(s)^2\leq5N$,
\[
 \left(\frac{\varrho_0(s)}{\varrho_j(s)}\right)^{m+1}
 \leq\left(1+\frac{4\pi^2j(j+1)}{5N}\right)^{-N/2}
 \leq\frac{1}{1+\frac{2\pi^2}{5}j(j+1)}.
\]
The second inequality uses $(1+x)^{N/2}\geq1+Nx/2$.
Since $\sum_{j\geq1}1/[j(j+1)]=1$, the complete farther-pole
contribution satisfies
\begin{equation}\label{eq:far-poles}
 \sum_{j\geq1}\left(\frac{\varrho_0(s)}{\varrho_j(s)}\right)^{m+1}
 <\frac{5}{2\pi^2}<\frac13.
\end{equation}
This explains the first part of the error budget: the normalized leading pole pair has amplitude one, the remaining pole pairs cost less than $1/3$, and a normalized derivative of any order $m\geq N$ has absolute value less than $1+1/3=4/3$. At $s=s_p$ we have $\theta_0(s_p)=\vartheta_p$ by
\eqref{eq:pole-geometry}, so the nearest-pair phase is $(n+1)\vartheta_p-\pi\gamma=p\pi$. By \eqref{eq:pole-series} and \eqref{eq:far-poles}, $(-1)^p\frac{\varrho_0(s_p)^{n+1}}{2n!}D^nf_\gamma(s_p)>\frac23,$ and for every $m\geq N$ in the same window, $|\varrho_0(s)^{m+1}D^mf_\gamma(s)/(2m!)|<4/3$. It remains to control the terms of \eqref{eq:FN-derivatives} with
$i<d$. Writing $\mu=d-i$ and using $n-\mu\geq N$ gives
\[
 \begin{aligned}
 &\left|\frac{\varrho_0(s)^{n+1}}{2a_dn!}\mathcal F_N(s)
    -\frac{\varrho_0(s)^{n+1}}{2n!}D^nf_\gamma(s)\right|\\
 &\quad\leq\frac43\sum_{\mu=1}^d
   \left|\frac{a_{d-\mu}}{a_d}\right|
   \frac{(n-\mu)!}{n!}\varrho_0(s)^\mu
 \leq\frac43\sum_{\mu=1}^d
   \left|\frac{a_{d-\mu}}{a_d}\right|
   \left(\frac{\sqrt{5N}}{N+1}\right)^\mu.
 \end{aligned}
\]
The right-hand side is precisely $\mathcal E_R(N)$ from
\eqref{eq:lower-error}, which is less than $1/3$ because
$N\geq N_{\rm cen}$ (it vanishes when $d=0$).
Subtracting this error from the nearest-pair margin proves
\eqref{eq:central-sign}.
\end{proof}

\subsection{Balanced real-axis evaluations for the two tails}

The pole estimate is not uniform at the two ends of the real line:
there the distances to distinct poles become comparable. Instead,
we return to the positive coefficient sequences in
\eqref{eq:positive-samples}. For each such sequence, the growth
factor $(k+\eta)^N$ is strongly log-concave in the discrete index.
Balancing its two neighboring terms gives explicit negative real
points where one term dominates all the others, fixing alternating signs.
We choose indices up to order $\sqrt N$ because the discrete curvature
of $\log(k+\eta)$ is of order $k^{-2}$: at that scale, raising
the terms to the $N$th power leaves a fixed domination margin.
Once the signs in all three regions exhaust the degree, no separate
complex zero count is needed.

\begin{lemma}[Uniform tail domination]\label{lem:tail}
Let $k_0\in\mathbb N$, let $b\in\R[k]$ have positive leading coefficient
and $b(k)>0$ for integers $k\geq k_0$, and let
$0\leq\eta\leq1$ with $k_0+\eta>0$. Set
\[
 S_N(w)\Def\sum_{k\geq k_0}b(k)(k+\eta)^Nw^{k-k_0},\qquad
 \nu=\lfloor\sqrt N/2\rfloor.
\]
Choose $k_1\geq k_0+1$ so that $b(k+1)\leq2b(k)$ for all integers
$k\geq k_1$, and $b(k)\leq b(j)$ whenever $k_0\leq k\leq j$ and
$j\geq k_1$. The constant $\Lambda$ below bounds the remaining, finitely
many coefficient ratios. The threshold $N_{\rm tail}$ has three separate tasks:
$400$ gives a uniform decay ratio $\varepsilon_j<1/5$ for $j\leq \nu$;
$4(k_1+1)^2$ ensures that this range extends beyond the exceptional
indices; and the logarithmic term forces $\Lambda\varepsilon_j\leq1/4$ for the
exceptional indices. Put
\begin{equation}\label{eq:tail-constants}
\begin{aligned}
 \Lambda&\Def\max\left\{2,
 \max_{k_0\leq k<k_1}\frac{b(k+1)}{b(k)},
 \max_{k_0\leq k<k_1}\frac{b(k)}{b(k+1)}\right\},\\
 N_{\rm tail}&\Def\left\lceil\max\{400,4(k_1+1)^2,
 2(k_1+1)^2\log(4\Lambda)\}\right\rceil.
\end{aligned}
\end{equation}
Such $k_1,\Lambda$ exist. For $N\geq N_{\rm tail}$ and $k_0+1\leq j\leq \nu$, the
radii
\begin{equation}\label{eq:tail-radii}
 \rho_j\Def\left(\frac{j-1+\eta}{j+1+\eta}\right)^{N/2}
\end{equation}
(when the dependence on $\eta$ matters, we write $\rho_j^{(\eta)}$)
lie strictly between $0$ and $1$, increase with $j$, and satisfy
\begin{equation}\label{eq:tail-dominance}
 \sum_{k\geq k_0,\,k\neq j}b(k)(k+\eta)^N\rho_j^{k-k_0}
 <b(j)(j+\eta)^N\rho_j^{j-k_0}.
\end{equation}
Consequently, for every $k_0+1\leq j\leq \nu$ one has
\begin{equation}\label{eq:tail-signs-real}
 \operatorname{sgn}S_N(-\rho_j)=(-1)^{j-k_0},
\end{equation}
and $S_N$ has at least $j-k_0$ distinct negative zeros in
$(-\rho_j,0)$.
\end{lemma}
\begin{proof}
The polynomial $b$ is eventually increasing and its successive ratios tend to one. Enlarging $k_1$ past that point and the finitely many earlier values establishes the two stated inequalities and ensures that all consecutive ratios and their reciprocals are at most $\Lambda$. The radius $\rho_j$ equalizes the growth terms with indices $j-1$ and $j+1$ after the slowly varying factor $b$ is omitted: $(j-1+\eta)^N\rho_j^{j-1}=(j+1+\eta)^N\rho_j^{j+1}.$ This is the reason for the geometric mean in \eqref{eq:tail-radii}. Put $\phi(x)\Def\log(x+\eta)$ and
$\mu_j\Def[\phi(j+1)-\phi(j-1)]/2$, so that $\log\rho_j=-N\mu_j$.
Strict concavity of $\phi$ gives
\[
 \delta_j\Def2\phi(j)-\phi(j-1)-\phi(j+1)
 =-\log\left(1-\frac1{(j+\eta)^2}\right)
 \geq\frac1{(j+\eta)^2}.
\]
Because its successive differences decrease, summing them forward
or backward from $j$ yields, for every $k\geq k_0$,
\begin{equation}
 \frac{(k+\eta)^N\rho_j^{k-k_0}}
 {(j+\eta)^N\rho_j^{j-k_0}}
 =e^{N(\phi(k)-\phi(j)-(k-j)\mu_j)}
 \leq \varepsilon_j^{|k-j|},\qquad \varepsilon_j\Def e^{-N\delta_j/2}.
\end{equation}
For clarity, when $k>j$ every successive difference in
$\phi(k)-\phi(j)$ is at most $\phi(j+1)-\phi(j)$, giving the
exponent bound $-(k-j)N\delta_j/2$; when $k<j$, each backward
difference is at least $\phi(j)-\phi(j-1)$ and gives the same
bound with $j-k$.

If $N\geq400$ and $j\leq \nu$, then
$j+\eta\leq(1/2+1/\sqrt N)\sqrt N\leq(11/20)\sqrt N$,
so $\varepsilon_j\leq e^{-200/121}<1/5$. Thus $400$ serves only to turn
the $O(\sqrt N)$ cutoff into a uniform numerical decay bound.
When $j\geq k_1$, the assumptions
on $b$ yield
$b(j+m)/b(j)\leq2^m$ and $b(j-m)/b(j)\leq1$ for
$1\leq m\leq j-k_0$. Thus the ratio of the sum in
\eqref{eq:tail-dominance} to its right side is at most
\[
 \sum_{m\geq1}(2\varepsilon_j)^m+\sum_{m\geq1}\varepsilon_j^m
 \leq\frac{2\varepsilon_j}{1-2\varepsilon_j}+\frac{\varepsilon_j}{1-\varepsilon_j}
 \leq\frac{11}{12}<1.
\]
For $j<k_1$, the adjacent ratio bound gives $b(k)/b(j)\leq \Lambda^{|k-j|}$ and $N\geq2(k_1+1)^2\log(4\Lambda)$ gives $\varepsilon_j\leq1/(4\Lambda)$. The same ratio is now bounded by $2\sum_{m\geq1}(\Lambda\varepsilon_j)^m
=\frac{2\Lambda\varepsilon_j}{1-\Lambda\varepsilon_j}\leq\frac23<1.$
This proves \eqref{eq:tail-dominance}. The radius ordering follows from the monotonicity of $(j-1+\eta)/(j+1+\eta)$. At the real point $w=-\rho_j$, inequality \eqref{eq:tail-dominance} implies that the term $b(j)(j+\eta)^N(-\rho_j)^{j-k_0}$ determines the sign of the whole sum. This proves \eqref{eq:tail-signs-real}. As $S_N(0)=b(k_0)(k_0+\eta)^N>0$ and the radii strictly increase, the intermediate value theorem gives one negative zero in
$(-\rho_{k_0+1},0)$ and one in each interval $(-\rho_{i+1},-\rho_i)$, $k_0+1\leq i<j$. These are $j-k_0$ distinct zeros. Their simplicity and the absence of further zeros will follow from the degree count at the end of the proof of Theorem~\ref{thm:universal}.
\end{proof}

\subsection{Joining the three regions}

We can now prove Theorem~\ref{thm:universal} by matching the
real-axis tail sign points with the central grid. It is important to
keep the boundary signs: the two connecting intervals contribute
zeros that are not consequences of any reciprocal symmetry. The
resulting sign changes will account for the full polynomial degree.

\begin{proof}[Proof of Theorem~\ref{thm:universal}]
Apply Lemma~\ref{lem:tail} to
$(b,k_0,\eta)=(R,0,\gamma)$ and
$(b,k_0,\eta)=(R^-,r_\gamma,1-\gamma)$, using the data
$(k_1^+,\Lambda_+)$ and $(k_1^-,\Lambda_-)$ and thresholds $N_{\rm tail}^+,N_{\rm tail}^-$ from
\eqref{eq:tail-constants}. The two tail thresholds $N_{\rm tail}^\pm$ already contain the
coefficient-dependent estimates, and $N_{\rm cen}$ contains all
central-pole estimates. The only additional requirement is
$N\geq4(d+1)^2$, which places the first and last central test
points strictly between the two tail boundaries. Thus a sufficient
common threshold is
\begin{equation}\label{eq:universal-threshold}
 N_0=\max\{N_{\rm tail}^+,N_{\rm tail}^-,N_{\rm cen},4(d+1)^2\}.
\end{equation}
Fix $N\geq N_0$ and write $\nu=\lfloor\sqrt N/2\rfloor$.
For the forward series in \eqref{eq:FN-forward}, the lemma gives
at least $\nu$ distinct negative zeros of $H_N$ in
$(-\rho_\nu^{(\gamma)},0)$. Define the boundary points
\begin{equation}
 u_\nu\Def\frac N2\log\frac{\nu+1+\gamma}{\nu-1+\gamma},\qquad
 v_\nu\Def\frac N2\log\frac{\nu+2-\gamma}{\nu-\gamma},
\end{equation}
so that $\rho_\nu^{(\gamma)}=e^{-u_\nu}$ and $\rho_\nu^{(1-\gamma)}=e^{-v_\nu}$. The zeros just found therefore correspond to $s>u_\nu$, and by \eqref{eq:tail-signs-real} the sign of $\mathcal F_N$ at $u_\nu$ is $(-1)^\nu$. For the reflected series \eqref{eq:FN-reverse}, factor out its first exponential to write
\[
 \mathcal F_N(-s)=(-1)^{n+r_\gamma}
 e^{-(r_\gamma+1-\gamma)s}
 \sum_{k\geq r_\gamma}(-1)^{k-r_\gamma}R^-(k)
 (k+1-\gamma)^N e^{-(k-r_\gamma)s}.
\]
The lemma gives at least $\nu-r_\gamma$ distinct real zeros
of $\mathcal F_N$ in the region $s<-v_\nu$. Recording the signs at both
boundary points, we have
\begin{equation}\label{eq:tail-signs}
 \operatorname{sgn}\mathcal F_N(u_\nu)=(-1)^\nu,\qquad
 \operatorname{sgn}\mathcal F_N(-v_\nu)=(-1)^{n+\nu}.
\end{equation}

It remains to show that the points \eqref{eq:central-grid} lie
strictly between the two boundaries. For $x>1$,
$\frac12\log((x+1)/(x-1))=\operatorname{arctanh}(1/x)>1/x$,
and for $0<\theta<\pi/2$, $\cot\theta<1/\theta$.
The angular distance from either selected endpoint to $0$ or $\pi$
is less than $\pi/2$ under $N\geq400$. Hence
\begin{equation}
\begin{aligned}
 u_\nu&>\frac{N}{\nu+\gamma},&
 s_{\nu+1}&<\frac{n+1}{\nu+1+\gamma},\\
 v_\nu&>\frac{N}{\nu+1-\gamma},&
 -s_{n-\nu-1}&<\frac{n+1}{\nu+2-\gamma}.
\end{aligned}
\end{equation}
Both desired comparisons reduce by cross-multiplication to
$N>(d+1)(\nu+\gamma)$ and
$N>(d+1)(\nu+1-\gamma)$. They follow from
$N>(d+1)(\nu+1)$, which holds for $N\geq4(d+1)^2$ since
$(d+1)(\nu+1)\leq N/2$. We conclude that
\begin{equation}
 -v_\nu<s_{n-\nu-1}<\cdots<s_{\nu+1}<u_\nu.
\end{equation}

Proposition~\ref{prop:central} gives
$\operatorname{sgn}\mathcal F_N(s_p)=(-1)^p$.
Consecutive central test points therefore have opposite signs.
The right boundary also has the opposite sign from $s_{\nu+1}$,
by \eqref{eq:tail-signs}; at the left boundary the exponents
$n+\nu$ and $n-\nu-1$ differ by the odd integer $2\nu+1$.
There are $n-2\nu-1$ central test points, so the intervals between
them and the two connecting intervals supply
$(n-2\nu-2)+2=n-2\nu$ distinct zeros in $(-v_\nu,u_\nu)$.
The three disjoint regions consequently contain at least
\begin{equation}
 (\nu-r_\gamma)+(n-2\nu)+\nu=n-r_\gamma
 =\deg H_N
\end{equation}
distinct negative real zeros. Since this equals the exact degree
from Lemma~\ref{lem:degree}, every zero has multiplicity one
and there are no additional real or nonreal zeros.
The threshold is independent of $N$, establishing the theorem.
\end{proof}

The proof makes no claim that $H_N$ is reciprocal. The reflection
acts on the kernel and produces the distinct positive sequence
$R^-$; its initial vanishing terms determine the degree correction.
The two tails and the central poles supply complementary sign
certificates that together exhaust the degree. This distinction
will be particularly useful for the Ehrhart application, where the
reflected sequence counts interior lattice points.

\section{Cartesian products and Ehrhart real-rootedness}
\label{sec:geometry}

The ordinary restoration theorem has a direct geometric application.
For a $d$-dimensional lattice polytope $P\subset\R^m$, write
$L_P(k)\Def\#(kP\cap\mathbb Z^m)$ for the number of lattice points in
the dilate $kP$, and $P^\circ$ for the relative interior of $P$. Its
Ehrhart series is
\begin{equation}
 \sum_{k\geq0}L_P(k)t^k=\frac{h_P^*(t)}{(1-t)^{d+1}},
\end{equation}
where $h_P^*(t)$ has nonnegative integer coefficients, constant
term one, and degree at most $d$ \cite{BR}. These are exactly the
hypotheses required of the initial numerator in
Theorem~\ref{thm:universal}; no positivity assumption on the real
values of $L_P(k)$ is necessary. The other elementary observation is
that lattice-point counts multiply under Cartesian products:
\begin{equation}\label{eq:ehrhart-product}
 L_{P\times Q}(k)=L_P(k)L_Q(k).
\end{equation}
Thus multiplying the Ehrhart polynomial by linear factors corresponds
to adjoining lattice segments.

\begin{theorem}[Restoration by fixed lattice segments]
\label{thm:all-polytopes}
Let $P$ be any lattice polytope and let $\ell\geq1$ be a fixed
integer. There exists $N_0=N_0(P,\ell)$ such that
\[
 h^*_{P\times[0,\ell]^N}(t)
\]
has only simple, strictly negative zeros for every integer
$N\geq N_0$. The threshold \eqref{eq:universal-threshold}, with
$R=L_P$ and $\gamma=1/\ell$, is sufficient.
\end{theorem}
\begin{proof}
The segment $[0,\ell]$ has Ehrhart polynomial $\ell k+1$,
so \eqref{eq:ehrhart-product} gives
\[
 L_{P\times[0,\ell]^N}(k)
 =L_P(k)(\ell k+1)^N=\ell^N(k+1/\ell)^NL_P(k).
\]
The denominator exponent of its Ehrhart series is $d+N+1$,
which agrees with \eqref{eq:HN-def}. Therefore
\begin{equation}
 h^*_{P\times[0,\ell]^N}(t)
 =\ell^N H_{1,(k+1/\ell)^NL_P}(t).
\end{equation}
The hypotheses of Theorem~\ref{thm:universal} hold because
$h_P^*$ has nonnegative coefficients and $h_P^*(0)=1$.
Since $1/\ell\in(0,1]$, that theorem proves the assertion;
the positive scalar $\ell^N$ does not change any zeros.
\end{proof}

The degree correction in the analytic proof also has a familiar
geometric interpretation. Let $\kappa(P)$ be the codegree of $P$,
namely the smallest positive integer for which $\kappa(P)P$ contains
a relative interior lattice point. Ehrhart--Macdonald reciprocity
gives, at nonnegative integers,
\begin{equation}
 (-1)^dL_P(-1-k)=\#\bigl((k+1)P^\circ\cap\mathbb Z^m\bigr).
\end{equation}
Thus the initial zero stretch of the reflected sequence in
\eqref{eq:two-sequences} records the absence of interior points in
small dilates: $r=d-\deg h_P^*=\kappa(P)-1$.
Combining this identity with Lemma~\ref{lem:degree} gives, for
$N\geq1$,
\begin{equation}
 \deg h^*_{P\times[0,\ell]^N}
 =d+N+1-\begin{cases}
 \kappa(P),&\ell\geq2,\\
 \max\{\kappa(P),2\},&\ell=1.
 \end{cases}
\end{equation}
The extra correction for a unit segment is the vanishing of its
first interior lattice-point count. In particular,
Theorem~\ref{thm:all-polytopes} does not require any additional
simplex factor or any restriction on the zeros of $L_P$.

\subsection{A quantitative bound from a weighted factorization}

The unrestricted existence theorem is not always the most effective
way to estimate a restoration threshold. When an Ehrhart polynomial
contains a binomial factor, Section~\ref{sec:absorption} gives an
alternative bound directly from a positive polynomial factor.
We record the correspondence because it also explains the geometric
meaning of integer weights in the weighted Euler transform.

\begin{proposition}[Weighted Ehrhart bound]\label{prop:weighted-ehrhart}
Suppose
\begin{equation}\label{eq:ehrhart-binomial}
 L_P(k)=\binom{k+c-1}{c-1}R(k),
\end{equation}
where $c$ is a positive integer and every real zero of $R$ belongs to $[-c,0]$.
Let $\ell\geq1$ satisfy $c\ell>1$. Then
$h^*_{P\times[0,\ell]^N}$ has only strictly negative real zeros
for every integer $N\geq N_0$, where $N_0$ is the explicit threshold
\eqref{eq:N0} computed from the monic product of the nonreal
conjugate-pair factors of $R$ with shift $\gamma=1/\ell$.
If there are no nonreal factors, $N_0=0$ is sufficient.
\end{proposition}
\begin{proof}
For nonnegative integer $k$, the binomial factor in
\eqref{eq:ehrhart-binomial} is $(c)_k/k!$. Hence the Cartesian
product formula gives
\[
 \begin{aligned}
 \sum_{k\geq0}L_{P\times[0,\ell]^N}(k)t^k
 =\ell^N\sum_{k\geq0}\frac{(c)_k}{k!}
     (k+1/\ell)^N R(k)t^k
=\ell^N\frac{H_{c,(k+1/\ell)^NR}(t)}
 {(1-t)^{c+\deg R+N}}.
 \end{aligned}
\]
Since $\deg L_P=c-1+\deg R=d$, this exponent is $d+N+1$,
and therefore the numerator is
$\ell^N H_{c,(k+1/\ell)^NR}$.
The positive leading coefficient of $L_P$ implies that of $R$;
moreover $0<1/\ell<c$ by $c\ell>1$. Apply
Corollary~\ref{cor:realroots} and Theorem~\ref{thm:absorb}.
Finally, the constant term of the Ehrhart numerator is one, so
zero is not among its roots.
\end{proof}

For the standard $(c-1)$-simplex $\triangle_{c-1}$, $L_{\triangle_{c-1}}(k)=\binom{k+c-1}{c-1}$ and $h^*_{P\times\triangle_{c-1}}=H_{c,L_P}.$ The first identity counts weak compositions of $k$ into $c$
parts, and the second follows from \eqref{eq:ehrhart-product}.
Thus an integer weight can be interpreted geometrically as a
simplex factor, even though Theorem~\ref{thm:all-polytopes} itself
needs no such factor.

\subsection{An exact threshold for a Reeve tetrahedron}

The general theorem proves eventual restoration but does not usually
give the smallest admissible $N$. The following example, closely
related to the counterexample to eventual real-rootedness under
Cartesian self-powers in \cite{BFJ}, shows that the threshold can
sometimes be determined exactly. Let
\[
 \mathcal Q\Def\operatorname{conv}\{(0,0,0),(1,0,0),(0,1,0),(1,7,8)\}.
\]
Its Ehrhart numerator and counting polynomial are
\begin{equation}\label{eq:reeve-data}
 h^*_{\mathcal Q}(t)=1+7t^2,\qquad
 L_{\mathcal Q}(k)=\frac{(k+1)(4k^2-k+3)}3.
\end{equation}
Indeed,
$L_{\mathcal Q}(k)=\binom{k+3}{3}+7\binom{k+1}{3}$,
which simplifies to the expression above. The quadratic factor has
discriminant $-47$, so Theorem~\ref{thm:all-polytopes} applies;
for segments of length two we can do better than an asymptotic bound.

\begin{proposition}\label{prop:reeve}
For $N\in\mathbb N$, the Ehrhart numerator
$h^*_{\mathcal Q\times[0,2]^N}$ is real-rooted if and only if
$N\geq2$.
\end{proposition}
\begin{proof}
Put $g_N\Def h^*_{\mathcal Q\times[0,2]^N}$. Multiplying the counting
polynomial by $2k+1$ corresponds to applying $2t\partial_t+1$
to its generating function. Since the denominator for $g_N$ is
$(1-t)^{N+4}$, direct differentiation gives
\begin{equation}
 g_{N+1}=\bigl[1+(2N+7)t\bigr]g_N+2t(1-t)g_N'.
\end{equation}
Starting from \eqref{eq:reeve-data} yields
\begin{align*}
 g_0(t)&=1+7t^2,\\
 g_1(t)&=1+7t+35t^2+21t^3,\\
 g_2(t)&=1+30t+224t^2+322t^3+63t^4\\
       &=(1+9t)(1+21t+35t^2+7t^3).
\end{align*}
The first polynomial has nonreal roots. The discriminant of the
cubic $g_1$ is $-59584<0$, so it too is not real-rooted.
For $\chi(t)=1+21t+35t^2+7t^3$, the values
\[
 \chi(-5)=-104,\quad \chi(-1)=8,\quad
 \chi(-1/2)=-13/8,\quad \chi(0)=1
\]
alternate in sign. Thus $\chi$ has three distinct negative zeros,
and the remaining factor $1+9t$ also has a negative zero;
so $g_2$ is real-rooted.

To propagate the conclusion, use \eqref{eq:AH}: if $g_N$ has only
negative real zeros, the interval transform of its counting
polynomial has all its roots in $[0,1]$, including possible roots
at $1$ accounting for degree loss. Adjoining another segment
multiplies that counting polynomial by $2(k+1/2)$.
The closed-interval assertion of Lemma~\ref{lem:linear}, with
$c=1$ and $\alpha=1/2$, preserves this root condition.
Returning by \eqref{eq:AH} proves real-rootedness for all $N\geq2$.
\end{proof}

Together, Sections~\ref{sec:ordinary} and \ref{sec:geometry}
show how a common kernel representation can support different kinds
of conclusions. Its logarithmic derivatives give the finite
coefficient cone and the quantitative weighted theorem, while the
geometry of its singularities, supplemented by two tail sign estimates,
gives eventual simple real-rootedness for arbitrary Ehrhart
numerators. The latter result concerns products with a fixed
segment; it makes no analogous claim for repeated Cartesian
\emph{self}-products of an arbitrary polytope.

\end{document}